\documentclass[a4paper,11pt, oneside]{article}
\usepackage[utf8]{inputenc}
\usepackage{graphicx}
\usepackage{xcolor}
\usepackage[spanish,english]{babel} 
\usepackage{amsfonts} 
\usepackage{amsthm} 
\usepackage{amsmath} 
\usepackage{amssymb}
\newcommand{\R}{{\mathbb R}}

\newcommand{\parder}[2]{\frac{\partial #1}{\partial #2}}

\usepackage[markup=default]{changes}

\usepackage{hyperref}
\newtheorem{remark}{Remark}
\newtheorem{lemma}{Lemma}
\newtheorem{theorem}{Theorem}

\begin{document}

\title{A Generalized Reynolds Model for Lubrication between Arbitrary Smooth Surfaces}

\author{Guy Bayada${}^{\ref{dir4}}$, Jos\'e M. Rodr\'{\i}guez${}^{\ref{dir1}, \ref{dir2}}$, Raquel Taboada-V\'azquez${}^{\ref{dir1}, \ref{dir3}}$}
\date{}

\maketitle

{\footnotesize 
\begin{enumerate}
\item CNRS Institut Camille Jordan, INSA de Lyon, Universit\'e de Lyon, Villeurbanne, France. E-mail: \\ guy.bayada@insa-lyon.fr. \label{dir4}
\item CITMAga, Santiago de Compostela, Spain. \label{dir1}
\item Department of Mathematics, Higher Technical University College of Architecture, Universidade da Coru\~na, A Coru\~na, Spain. E-mail: jose.rodriguez.seijo@udc.es. \label{dir2}
\item Department of Mathematics, School of Civil Engineering, Universidade da Coru\~na, A Coru\~na, Spain. E-mail: raquel.taboada@udc.es. \label{dir3}
\end{enumerate}
}

\begin{abstract}
This article presents a lubrication model valid for arbitrary smooth surface geometries, generalizing the classical Reynolds equation. We provide a comprehensive comparison of our model, which is derived formally using asymptotic expansion theory, with several existing models, showing that this new model recovers, as particular cases, models used in diverse engineering contexts. This includes cylindrical, spherical, and conical bearings. These comparisons highlight the versatility and broad application of the proposed model. In the case of the spherical bearing, the possible geometric singularity at a pole is analyzed rigorously (existence and uniqueness of a weak solution)
and by numerical simulations.
\end{abstract}

\section{Introduction} 

The Reynolds equation, which describes the pressure in a thin film under lubrication assumptions, has been the subject of numerous studies since its introduction in 1886 (see \cite{Reynolds}). Most of these studies are in the field of engineering and are devoted to the generalization of its range of applicability, considering, for example, non-Newtonian flow, elastic surfaces, or various roughness patterns on the surrounding surfaces (see, for example, \cite{BayadaChambat1986, Cimatti1983, Cimatti1987, Dridi, Elrod, OdenWu}). In its most common form, the Reynolds equation is derived under the hypothesis that one of the two surfaces confining the lubricant is flat. Although this assumption may hold locally, it is not valid in many practical cases, leading several authors to propose alternative versions of the Reynolds equation in which neither of the two bounding surfaces is flat. Examples include the usual journal bearing, in which the lubricant fills the space between two nearby cylinders, and the spherical bearing, where the lubricant is contained between two (partial) spheres.

The outline of the paper is as follows. After Section \ref{sec-intro}, mainly devoted to a bibliographic overview, we present in Section \ref{sec-model} a generalization of the Reynolds equation, derived in \cite{RodTab2022}, which applies to lubricant flow between two non-flat surfaces. To emphasize the general nature of our model, which, through a unified geometric formulation, extends the Reynolds equation to the case of two arbitrary smooth surfaces, we proceed with a comparative analysis of our model and various models found in the literature. In  Section \ref{sec-cylinders}, we compare  our model with those proposed in \cite{BayadaChambat1991} and \cite{KimJangHa2012}, where the lubricant is considered to be located between two closely spaced cylinders. In Section \ref{sec-conical-bearing}, we compare it with the model in \cite{KimJangHa2012}, which considers lubricant flow between two cones, and in Section \ref{sec-spheres}, we compare it with models found in \cite{GoenkaBooker1980, KimJangHa2012, Jin2006, Meyer2003}, where the lubricant is assumed to be between two spheres. In Subsections~\ref{sub-sec-6-2}--\ref{sub-sec-new-6-4}, we examine in greater detail the singular problem that arises when the spherical bearing has a single supply
hole and we demonstrate the existence and uniqueness of its solution. In Subsection \ref{sub-sec-6-5}, we show numerically that the case of a spherical bearing with a single supply hole cannot be obtained as a limiting case of the two supply hole configuration by letting the radius of one of the apertures approach zero. Finally, in Section \ref{sec-conclusions}, we draw some conclusions.

\section{Background} \label{sec-intro}
The standard lubrication model considers a fluid flow confined between a flat surface lying in the $[xOy]$ plane and  moving  with velocity $(U_x,U_y)$ and an upper fixed surface defined by $z=h(x,y)$. Assuming a Newtonian fluid with a no-slip boundary condition and a small Reynolds number, it is possible to prove that, when the gap $ h $ is small, the pressure $p$ does not depend on $z $ and  obeys the equation
 \begin{equation}
 \parder{}x \left( \frac {1} {12 \mu}\rho   h^3\,\parder{p}x \right)+\parder{}y \left( \frac {1} {12 \mu}\rho   h^3\,\parder{p}y \right)=\frac{U_x}{2}\parder{}{x}(\rho  h)+\frac{U_y}{2}\parder{}{y}(\rho  h),
 \label{eq:reynolds cartesien statique}
\end {equation}
which is formulated on the domain $\Omega$, defined as the projection, onto the plane $[xOy]$, of the volume occupied by the fluid, and where 
$\mu$ and $\rho$ are, respectively, the dynamic viscosity and the density of the fluid.

The proof (see \cite{BayadaChambat1986,Cimatti1983,Cimatti1987}) relies on the introduction of a small parameter $\varepsilon$ such that $h=\varepsilon H$ with $H$ fixed. Starting from the (Navier--)Stokes system in $\Omega\times [0, h(x,y)]$ and rewriting these equations, after rescaling $z$, in the fixed domain $\Omega\times [0, H(x,y)]$, estimates for the velocity and pressure are obtained. From these estimates and compactness arguments, it follows that, as $\varepsilon\to 0$, the pressure converges to a function $p$ independent of $z$ and satisfying \eqref{eq:reynolds cartesien statique}.

If the upper surface is moving, so that $z=h(x,y,t)$, the Reynolds equation contains an additional term 
\begin{equation}
 \parder{}x \left( \frac {1} {12 \mu}\rho   h^3\,\parder{p}x \right)+\parder{}y \left( \frac {1} {12 \mu}\rho   h^3\,\parder{p}y \right)=\frac{U_x}{2}\parder{}{x}(\rho  h)+\frac{U_y}{2}\parder{}{y}(\rho  h)+\parder{}{t}( \rho h),
 \label{eq:reynolds cartesiendynamique}
\end {equation} 
and time $t$ acts as a parameter. The proof of the convergence can be found in \cite{BayadaChambatCiuperca1999}.

The assumption that one of the surfaces confining the lubricant is flat is not valid in many devices. Consequently, numerous articles have used modified versions of the Reynolds equation to study the mechanical properties of such devices. Most of these studies introduce an equation like \eqref{eq:reynolds cartesiendynamique} directly in cylindrical or spherical coordinates, or simply neglect the curvature of the surfaces. For example, in \cite{KimJangHa2012} the authors propose models for spherical, journal, and conical bearings, providing only limited details on their derivation.

Let us consider, for example, a journal bearing, a common device consisting of a circular shaft rotating with angular velocity $\omega$ inside a circular bearing of radius $R$ (as found in alternators, car engines, etc.). To analyze the mechanical behavior of this device, the Reynolds equation is usually assumed to be valid with $x$ representing the coordinate along the perimeter of the bearing. Introducing the polar coordinate $\theta=x/R$, the following equation is used when the center of the shaft is fixed and the gap is defined by $h(\theta)$ (see \cite{Freneetal1997}):
\begin{equation}
 \parder{}\theta \left( \frac {1} {12 R^2 \mu}\rho   h^3\,\parder{p}\theta \right)+\parder{}y \left( \frac {1} {12 \mu}\rho   h^3\,\parder{p}y \right)=\frac{\omega}{2}\parder{}{\theta}(\rho  h) 
 \label{eq:reynolds cylindrique}
\end{equation}

Another example is a spherical bearing, which is essentially a three-dimensional device consisting of an inner (partial) spherical surface moving within a cavity. It is used, in particular, to model the articulation between the femoral head and the acetabular cup in a hip implant (see \cite{Jin2006}). The equation most often used is the Reynolds equation \eqref{eq:spherical-reynolds}, which is is usually written by adapting \eqref{eq:reynolds cartesiendynamique} to spherical coordinates by means of a change from Cartesian to spherical coordinates, 
\begin{equation}
 \frac{1}{\sin( \varphi)}\parder{}\varphi \left( \frac {1} {12 R^2 \mu}\rho   h^3 \sin(\varphi)\,\parder{p}\varphi \right)+ \frac{1}{\sin^2( \varphi)}\parder{}\theta\left( \frac {1} {12 R^2\mu}\rho   h^3\,\parder{p}\theta\right)=F_1(\rho,\varphi,\theta,t)
 \label{eq:spherical-reynolds}
\end{equation}
where $\varphi$ is the polar angle and $\theta$ the azimuthal angle  (see Figure \ref{Coordenadas-esferas}), $F_1$ is a known function of the surface velocities of the bearing and the gap $h(\varphi,\theta,t)$.
 
Another approach found in the literature consists of formally rewriting equation \eqref{eq:reynolds cartesien statique} by replacing the Cartesian coordinates with the spherical coordinates, without transforming the differential operators (see \cite{Dengetal2020}):
\begin{equation}
 \parder{}\varphi \left( \frac {1} {12 \mu}\rho   h^3\,\parder{p}\varphi \right)+\parder{}\theta \left( \frac {1} {12 \mu}\rho   h^3\,\parder{p}\theta \right)=F_2(\rho,\varphi,\theta,t) 
 \label{eq:reynolds spherique douteuse}
\end {equation}

Several attempts have been made to provide a more rigorous justification of the Reynolds equations adapted to non-flat geometries, such as those given in \eqref{eq:reynolds cylindrique} or \eqref{eq:spherical-reynolds}. Perhaps the first such attempt is due to Elrod. In \cite{Elrod} the author considered a slipper bearing, consisting of a circular shaft rotating within a partial bearing. An asymptotic expansion of the velocity and pressure fields is introduced into the Navier--Stokes equations, which are rewritten in polar coordinates. The Reynolds equation \eqref{eq:reynolds cylindrique} is formally recovered, and an additional term corresponding to a second-order approximation is also proposed. It is worth mentioning that, in contrast to almost all other references in the mechanical engineering literature, Elrod is, to the best of our knowledge, one of the few authors to use an asymptotic expansion and to start from the Navier--Stokes system rather than from a thin-film approximation of the flow.

 Although this result represents a first step towards justifying \eqref{eq:reynolds cylindrique}, it remains formal.

The rigorous proof of the convergence of the pressure in the Stokes equations to the solution of \eqref{eq:reynolds cylindrique} is given in \cite{BayadaChambat1991} for the case of an infinitely long bearing. In this work, the second term on the left hand side of the equation vanishes, since the pressure does not depend on the axial coordinate; the Stokes system is rewritten in polar coordinates, and the convergence of the velocity field components is proved in the corresponding domain. This, in turn, implies the convergence of the pressure in a suitable space.

Equation \eqref{eq:spherical-reynolds} was first proposed  by Goenka--Booker in \cite{GoenkaBooker1980}, without any discussion of its derivation, and was used to perform static and dynamic analysis of hip implants via the finite element method. In \cite{Meyer2003}, Meyer considered a more general situation in which the inclination of the shell is non-zero, unlike the model proposed by Goenka-Booker. The starting point is the Navier--Stokes equations written in spherical coordinates. By making the usual lubrication assumptions and following the same procedure as for Cartesian coordinates, she was able to obtain a generalization of the equation proposed in \cite{GoenkaBooker1980}. The resulting equation is an extension of \eqref{eq:spherical-reynolds} with a different right hand side and a different expression for the gap. A further modification of the velocity terms on the right hand side of \eqref{eq:spherical-reynolds} was proposed by Askari and Andersen \cite{AskariAndersen2019} to account for both the rotational and translational motions of the femoral head. More generally, determining the appropriate velocity boundary conditions to be incorporated into the right-hand side of the Reynolds equation remains a challenging issue, as frequently pointed out in the literature (see \cite{AskariAndersen2019, Chaoetal2018}).

\section{A new generalized lubrication model} \label{sec-model}

The behavior of an incompressible viscous fluid flowing between two very close smooth surfaces, which may also be in motion, is studied in \cite{RodTab2022,RodTab2022b}. In these works, a new generalized lubrication model is formally derived by means of the method of asymptotic expansions.

To introduce this new model, let us parametrize one of the bounding surfaces as follows:
\begin{equation}
\vec{X}_t(\xi_1,\xi_2)=\vec{X}(\xi_1,\xi_2,t)=(X_1(\xi_1,\xi_2,t),X_2(\xi_1,\xi_2,t),
X_3(\xi_1,\xi_2,t)) \label{param}
\end{equation}
and let us define the three-dimensional thin domain, $\Omega_t$, 
filled with a fluid, that varies with time $t \in [0, T]$, in the following way 
\begin{eqnarray}\Omega_t&=&\left\{ (x_1,x_2,x_3) \in {\R}^3: 
\right . \nonumber \\
&&X_i(\xi_1,\xi_2,t) \le x_i \le X_i(\xi_1,\xi_2,t) + h(\xi_1,\xi_2,t)N_i(\xi_1,\xi_2,t), \quad \textrm{if } N_i(\xi_1,\xi_2,t) \ge 0, \nonumber \\ 
&&X_i(\xi_1,\xi_2,t) + h(\xi_1,\xi_2,t)N_i(\xi_1,\xi_2,t) \le x_i \le X_i(\xi_1,\xi_2,t), \quad \textrm{if } N_i(\xi_1,\xi_2,t) \le 0, \nonumber \\
&&\left. (i=1,2,3), \ (\xi_1,\xi_2)\in D\subset \mathbb{R}^2
\right\} \label{eq-o-domain} \end{eqnarray} 
where $h(\xi_1,\xi_2,t)$ is the gap between the two surfaces (film thickness) and $\vec{N}(\xi_1,\xi_2,t)$ is the unit normal vector to the surface parametrized by $\vec{X}_t$. The gap is supposed to be small relative to the dimensions of the bounding
surfaces and satisfies, 
\begin{equation}
h(\xi_1,\xi_2,t) \ge h_0 > 0, \quad \forall \ (\xi_1,\xi_2)\in D\subset \mathbb{R}^2, \ \forall \ 
t\in [0,T]. \label{he}
\end{equation}

The new model was derived from the Navier--Stokes equations using asymptotic analysis, considering a non-dimensional parameter related to $h$ as the small parameter. As a first step, the following change of variables was introduced: 
\begin{eqnarray}
    x_i &=& X_i(\xi_1,\xi_2,t)+ \xi_3 h(\xi_1,\xi_2,t)N_i(\xi_1,\xi_2,t) \quad (i=1,2,3) \label{eq-2-cv}
\end{eqnarray}
where $(\xi_1,\xi_2)\in D$ and $\xi_3 \in[0,1]$. 

The basis $\left\{
\vec{a}_1,\vec{a}_2,\vec{a}_3\right\}$ 
is then introduced, defined by
\begin{eqnarray}
 \vec{a}_1(\xi_1,\xi_2,t)&=&\dfrac{\partial \vec{X}(\xi_1,\xi_2,t)}{\partial \xi_1} \label{base_a1} \\
 \vec{a}_2(\xi_1,\xi_2,t)&=&\dfrac{\partial \vec{X}(\xi_1,\xi_2,t)}{\partial \xi_2}\\
 \vec{a}_3(\xi_1,\xi_2,t)&=& \vec{N}(\xi_1,\xi_2,t) \label{base_a3}
\end{eqnarray} Here, we assume that $\vec a_1,\vec a_2$ are linearly independent.

The resulting generalized lubrication model is given below (see equation (102) in \cite{RodTab2022}):
\begin{eqnarray}
&&%
\hspace*{-0.9cm}
\dfrac{1}{\sqrt{A^{0}}} \operatorname{div} \left (
\dfrac{h^{3} }{ \sqrt{A^{0}}} M \nabla p \right ) =12\mu
\dfrac{\partial h}{\partial t} 
+ 12\mu\frac{h A^1}{A^0}\left ( \frac{\partial \vec{X}}{\partial t} \cdot \vec{a}_3 \right )
\nonumber
\\
&&%
\hspace*{-0.5cm}%
{} - 6\mu \nabla h\cdot (\vec{W}-\vec{V}) +
\dfrac{6\mu h}{\sqrt{A^{0}}} \operatorname{div} (\sqrt{A^{0}}(\vec{W} +
\vec{V}))
\label{Reynolds_gen}
\end{eqnarray} 
where $p$ is the approximation of the pressure 
and $\vec{V}=(V_1,V_2)$ and $\vec{W} =(W_1,W_2)$ are such that
$V_1 \vec{a}_1+V_2 \vec{a}_2$ and $W_1\vec{a}_1+W_2\vec{a}_2$ represent  the tangential velocities at the bounding surfaces, $\mu$ is the dynamic viscosity, and the coefficients are defined as follows:
\begin{eqnarray}
&&A^0=EG-F^2=\|\vec{a}_1 \times \vec{a}_2\|^2 \label{A0} \\
&&A^1=-eG-gE+2fF \label{A^1} \\
&&M=\begin{pmatrix}G &
-F\\
-F &
E\end{pmatrix}\label{M}\\
&&\operatorname{div}(f_{1},f_{2})=
\dfrac{
\partial f_{1}}{\partial \xi _{1}} +
\dfrac{
\partial f_{2}}{\partial \xi _{2}}
\label{div_def}
\\
&&\nabla f= \left ( \dfrac{
\partial f}{\partial \xi _{1}},
\dfrac{
\partial f}{\partial \xi _{2}}\right )
\label{grad_def}
\end{eqnarray}
where $E$, $F$, and  $G$ are the coefficients of the first  fundamental form of the surface parametrized by $\vec{X}$ while $e$, $f$, and $g$ denote the coefficients of the second fundamental form:
\begin{eqnarray}
&&E = \vec{a}_1 \cdot \vec{a}_1, \quad F = \vec{a}_1 \cdot \vec{a}_2, \quad G = \vec{a}_2 \cdot \vec{a}_2, \label{eq-FF-1} \\
&&e = \dfrac{\partial \vec{a}_1}{\partial \xi_1} \cdot \vec{a}_3, 
\quad f = \dfrac{\partial \vec{a}_1}{\partial \xi_2} \cdot \vec{a}_3 = \dfrac{\partial \vec{a}_2}{\partial \xi_1} \cdot \vec{a}_3, \quad g = \dfrac{\partial \vec{a}_2}{\partial \xi_2} \cdot \vec{a}_3. \label{eq-FF-2}
\end{eqnarray}

Note that the coefficients defined in \eqref{eq-FF-1}-\eqref{eq-FF-2}, and therefore the coefficients defined in \eqref{A0}-\eqref{M}, depend solely on the geometry of the surface parametrized by $\vec{X}$ (and on the chosen parametrization). 

We also obtain the following approximation for the velocity field
\begin{eqnarray}
&&\hspace*{-0.2cm} \vec{u}= u_1\vec{a}_1 + u_2\vec{a}_2 
+ u_3\vec{a}_3 \label{uieps} \\
&&\hspace*{-0.2cm} u_1 =\dfrac{h^2 (\xi_3^2-\xi_3)}{2\mu
A^0}\left( G \dfrac{
\partial p}{\partial \xi_1}- F \dfrac{
\partial p}{\partial \xi_2}\right)+\xi_3(W_1-
V_1)+ V_1\label{u1_0_lub}\\
&&\hspace*{-0.2cm}
 u_2=\dfrac{h^2 (\xi_3^2-\xi_3)}{2\mu A^0}\left(E\dfrac{
\partial p}{\partial \xi_2}- F \dfrac{
\partial p}{\partial \xi_1}\right)+\xi_3 (W_2-V_2)+
V_2 \label{u2_0_lub}
\\&&\hspace*{-0.2cm}
u_3 =  \dfrac{\partial \vec{X}}{\partial t} \cdot \vec{a}_3
\label{u30_lub}
\end{eqnarray}

\begin{remark} \label{remark-1}
When deriving \eqref{Reynolds_gen} in \cite{RodTab2022}, $h$ is assumed to be small, and $p$ is of the same order as $h^{-2}$, so that the left-hand side of equation \eqref{Reynolds_gen} is of the same order as $h$. In some practical examples, $\dfrac{\partial \vec{X}}{\partial t}$ is also of the same order as $h$, making the term  $\displaystyle 12\mu\frac{h A^1}{A^0}\left ( \frac{\partial \vec{X}}{\partial t} \cdot \vec{a}_3 \right )$ of the order of $h^2$ and therefore can be neglected in \eqref{Reynolds_gen}. In that case, $\dfrac{\partial \vec{X}}{\partial t}$ can also be disregarded in \eqref{u30_lub}, so that $u_3=0$.
\end{remark}

In the subsequent sections, we will compare the model \eqref{Reynolds_gen}, \eqref{uieps}-\eqref{u30_lub}, which was presented above, with several models derived in 
\cite{BayadaChambat1991, GoenkaBooker1980, KimJangHa2012, Jin2006, Meyer2003} to show that our model recovers, as particular cases, the models that the cited authors studied separately.

\section{The case of a journal bearing} \label{sec-cylinders}

In this section, we will consider the case where the lubricant is located between two closely spaced cylinders. This configuration, known as a ``journal bearing'', is a classical configuration in tribology. In the standard approach to this type of problem, the outer cylinder is approximated by a plane. However, some authors have proposed models that account for the curvature of both surfaces (see, for example, \cite{BayadaChambat1991} or \cite{KimJangHa2012}).

Let us parametrize the inner cylinder as follows
\begin{equation}\vec{X}(\xi_1,\xi_2)=(R\cos\xi_1,R\sin \xi_1,\xi_2), \quad (\xi_1,\xi_2)\in D=[0,2\pi]\times [0, L]. \label{paramet_cil}\end{equation}

\begin{figure}[htbp]
\begin{center}
\includegraphics[width=6cm]{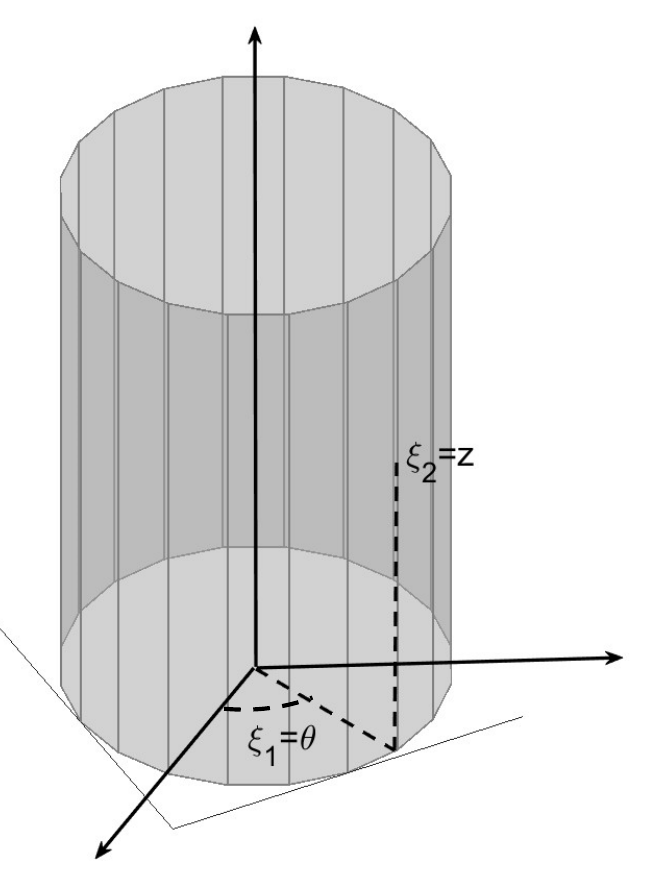}
\caption{Coordinates $(\xi_1,\xi_2)$ used in the parametrization \eqref{paramet_cil}}
\label{Coordenadas-cilindros}
\end{center}
\end{figure}

 The parameters $\xi_1$, $\xi_2$ correspond to the azimuthal angle ($\xi_1 =\theta$) and the axial coordinate ($\xi_2=z$), respectively (see Figure \ref{Coordenadas-cilindros}). If the axis of the  outer cylinder is defined at each instant by
\begin{equation}
x_1=c_1(t), \quad x_2=c_2(t), \label{outerAxis}
\end{equation}
then the gap between the two cylinders is usually written as 
\begin{equation}
 h(\xi_1,\xi_2,t)= c_0 +c_1(t)\cos \xi_1+c_2(t)\sin \xi_1 \label{hec}
\end{equation} 
where the following condition must be satisfied:
\begin{equation}\sqrt{c_1^2(t)+c_2^2(t)} < \dfrac{c_0}{2}. \label{cond_h0_c1c2}\end{equation}

\begin{remark} \label{remark-h-cylinders}
If \eqref{paramet_cil} gives the parametrization of the inner cylinder and 
\begin{equation}
\vec{X}_{out}(\xi_1,\xi_2)=((R+h)\cos\xi_1,(R+h)\sin \xi_1,\xi_2), \quad (\xi_1,\xi_2)\in D=[0,2\pi]\times [0, L] \label{paramet-outer}
\end{equation}
is the parametrization of the outer cylinder, whose radius is $R + c_0$, it is straightforward to verify that the exact expression for $h$ is 
\begin{equation}
h = c_1(t)\cos \xi_1+c_2(t)\sin \xi_1 - R + 
\sqrt{(R+c_0)^2 + (c_1(t)\cos \xi_1+c_2(t)\sin \xi_1)^2 - 
(c_1(t)^2 + c_2(t)^2)}
\end{equation}
However, since the coefficients $c_0$, $c_1$ and $c_2$ are small compared with $R$ (due to the smallness of $h$), the following approximation is often used: 
\begin{equation}
\sqrt{(R+c_0)^2 + (c_1(t)\cos \xi_1+c_2(t)\sin \xi_1)^2 - 
(c_1(t)^2 + c_2(t)^2)} \simeq R + c_0 
\end{equation}
which yields \eqref{hec}. In addition, condition \eqref{cond_h0_c1c2} ensures that the two cylinders do not come into contact.
\end{remark}

From the parametrization \eqref{paramet_cil}, we can compute the basis vectors defined in \eqref{base_a1}-\eqref{base_a3}, that in this case are given by
\begin{eqnarray}
 \vec{a}_1(\xi_1,\xi_2,t)&=&R(-\sin \xi_1,\cos \xi_1,0) \label{base_a1c} \\
 \vec{a}_2(\xi_1,\xi_2,t)&=&(0,0,1)\\
 \vec{a}_3(\xi_1,\xi_2,t)&=& (\cos \xi_1,\sin \xi_1,0) \label{base_a3c}
\end{eqnarray}

Consequently, the coefficients \eqref{A0}-\eqref{M} and \eqref{eq-FF-1}-\eqref{eq-FF-2} are:
\begin{align}
&E = R^2, \quad F=0, \quad G=1, \quad e = -R, \quad f=0, \quad g=0, \\
&A^0 = R^2, \quad A^1 = R, \quad M=\begin{pmatrix} 
1 & 0 \\ 0 & R^2
\end{pmatrix}.
\end{align}

Therefore, equation \eqref{Reynolds_gen}, taking into account that  $\partial\vec X/\partial t=\vec0$, becomes:
\begin{eqnarray}
&&%
\hspace*{-0.9cm}
\dfrac{1}{R^2} \dfrac{
\partial }{\partial \xi_1}\left (
h^{3} \dfrac{
\partial p}{\partial \xi_1}  \right )+ \dfrac{
\partial }{\partial \xi_2}\left (
h^{3} \dfrac{
\partial p}{\partial \xi_2}  \right ) =12\mu
\dfrac{\partial h}{\partial t}
- 6\mu \nabla h\cdot (\vec{W}-\vec{V}) +
6\mu h \operatorname{div} (\vec{W} +
\vec{V})
\label{Reynolds_gen_cil}
\end{eqnarray}

As a particular case, let us consider the usual situation in which the inner cylinder is rotating with angular velocity $\omega$, while the outer cylinder remains stationary. Then, the tangential velocity of the inner cylinder is $\omega R(-\sin \xi_1,\cos \xi_1,0)$ and, since $\| \vec{a}_1 \| = R$, the velocity components are
\begin{eqnarray}
\vec{V}&=& (\omega,0)   \label{Vepsc}\\
\vec{W}&=&\vec{0} \label{Wepsc}
\end{eqnarray}

Substituting \eqref{Vepsc}-\eqref{Wepsc} into the generalized Reynolds equation \eqref{Reynolds_gen_cil}, and taking into account  that $h$ does not depend on $\xi_2$, the equation reduces to
\begin{eqnarray}
&&\hspace*{-0.5cm}\dfrac{
\partial }{\partial \xi_1} \left[ \dfrac{h^{3}}{R^2}\dfrac{
\partial p}{\partial \xi_1}\right]
+ h^{3}\dfrac{
\partial^2 p}{\partial \xi_2^2}=12\mu \dfrac{\partial h}{\partial t} +
6\mu\dfrac{\partial h}{\partial \xi_1}  \omega \label{Rey_cil_e}
\end{eqnarray}

This equation is the same as the one obtained in \cite{KimJangHa2012}. In addition, if the density $\rho$ in \eqref{eq:reynolds cylindrique} is constant and the gap $h$ does not depend on time, then   \eqref{eq:reynolds cylindrique}, multiplied by $12\mu$, coincides with \eqref{Rey_cil_e} (with $\theta=\xi_1$ and $y=\xi_2$). Furthermore, if we assume that the gap is time-independent and the pressure does not depend on the coordinate  $\xi_2$ (corresponding to an infinitely long bearing), 
we have $\dfrac{
\partial p}{\partial \xi_2}=\dfrac{\partial h}{\partial t}=0$, and then equation \eqref{Rey_cil_e} also coincides with the one proposed in \cite{BayadaChambat1991}.

Finally, the velocity components can be approximated by:
\begin{eqnarray}
u_1&=& \dfrac{h^2 (\xi_3^2-\xi_3)}{2\mu
R^2}\dfrac{
\partial p}{\partial \xi_1} -\xi_3
\omega+ \omega\label{u1_cil}\\
u_2&=&  \dfrac{h^2 (\xi_3^2-\xi_3)}{2\mu }\dfrac{
\partial p}{\partial \xi_2}  \label{u2_cil}\\
u_3 &=&0\label{u3_cil}
\end{eqnarray}

Consequently, the velocity vector in Cartesian coordinates is 
\begin{eqnarray}
\vec{u}&=& (-R \sin\xi_1 u_1, R \cos\xi_1 u_1,
  u_2) \label{cambio_base_u3}
\\
& =& \left ( \dfrac{h^2 (\xi_3^2-\xi_3)}{2\mu
R}\dfrac{
\partial p}{\partial \xi_1} + R\omega ( 1 - \xi_3) 
\right ) (-\sin \xi_1,\cos \xi_1,0) + 
\left ( \dfrac{h^2 (\xi_3^2-\xi_3)}{2\mu }\dfrac{
\partial p}{\partial \xi_2} \right ) (0,0,1)
\end{eqnarray}

\section{The case of a conical bearing} \label{sec-conical-bearing}

\begin{figure}[htbp]
\begin{center}
\includegraphics[width=6cm]{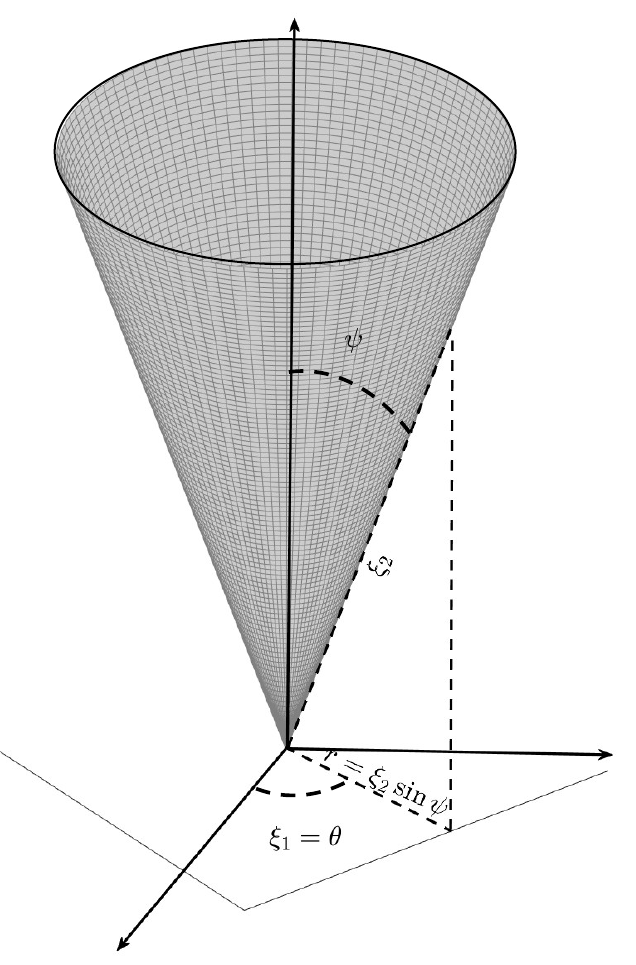}
\caption{Coordinates $(\xi_1,\xi_2)$ used in the parametrization \eqref{paramet_cono}}
\label{Coordenadas-conos}
\end{center}
\end{figure}

This section is dedicated to the case in which the two bounding surfaces are cones. We parametrize the inner surface as follows:
\begin{align}
\vec{X}(\xi_1,\xi_2) = &\, (\xi_2 \sin \psi \cos \xi_1,\xi_2 \sin \psi \sin \xi_1, \xi_2 \cos \psi), \nonumber \\
&\, (\xi_1, \xi_2) \in D = [0, 2\pi] \times [\ell_0, L], \label{paramet_cono}
\end{align}
where $r = \xi_2 \sin \psi$, $\theta = \xi_1$ are the polar coordinates in the plane $Oxy$, $\psi$ is the angle ($0 < \psi < \pi/2$) that the cone forms with the positive part of the $Oz$ axis (see Figure \ref{Coordenadas-conos}), and $\xi_2 = \ell_0 > 0$ is the position of the lower supply hole. 

For this parametrization, the basis vectors defined in \eqref{base_a1}--\eqref{base_a3} take the following form:
\begin{align}
\vec{a}_1(\xi_1,\xi_2)&= \xi_2 \sin \psi (-\sin\xi_1,\cos\xi_1,0)\\
\vec{a}_2(\xi_1,\xi_2)&=( \sin \psi \cos \xi_1, \sin \psi \sin \xi_1,  \cos \psi )\\
\vec{a}_3(\xi_1,\xi_2) = \vec{N}(\xi_1,\xi_2)&=(\cos\psi \cos\xi_1, \cos\psi \sin\xi_1,-\sin\psi)
\end{align}

The coefficients defined in \eqref{A0}--\eqref{M} and \eqref{eq-FF-1}--\eqref{eq-FF-2} are therefore given by:
\begin{align}
&E = \xi_2^2\sin^2 \psi, \quad F=0, \quad G=1, \quad e = -\xi_2\sin \psi \cos \psi, \quad f=0, \quad g=0, \\
&A^0 = \xi_2^2\sin^2 \psi, \quad A^1 = \xi_2\sin \psi \cos \psi, \quad M=\begin{pmatrix} 
1 & 0 \\ 0 & \xi_2^2\sin^2 \psi
\end{pmatrix}.
\end{align}

Thus, the generalized Reynolds equation \eqref{Reynolds_gen}, since  $\partial\vec X/\partial t=\vec0$,
reduces to 
\begin{eqnarray}
&&%
\hspace*{-0.9cm}
\dfrac{1}{\xi_2^2 \sin^2 \psi} \dfrac{\partial}{\partial \xi_1}\left (
h^{3}  \dfrac{\partial p}{\partial \xi_1} \right )+\dfrac{1}{\xi_2} \dfrac{\partial}{\partial \xi_2}\left( h^{3}  \xi_2  \dfrac{\partial p}{\partial \xi_2}  \right ) =12\mu
\dfrac{\partial h}{\partial t}  - 6\mu \nabla h\cdot \left ( \vec{W} - \vec{V} \right ) \nonumber \\
&&%
\hspace*{-0.1cm} 
{} +
\dfrac{6\mu h }{\xi_2} \operatorname{div} \left (\xi_2 \left ( \vec{W} + \vec{V} \right ) \right )
\label{Reynolds_gen_cono}
\end{eqnarray}

If, as in \cite{KimJangHa2012}, we assume that $W_1 = W_2 = V_2=0$ and that $V_1$ does not depend on $\xi_1$, then equation \eqref{Reynolds_gen_cono} coincides with equation (5) in \cite{KimJangHa2012}.

\begin{remark}
For practical reasons related to the manufacturing of the device, we assume that $\xi_2 \ge \ell_0 > 0$ (the apex is excluded), so \eqref{Reynolds_gen_cono} is a well-posed problem, if the appropriate boundary conditions are imposed.
\end{remark} 

\section{The case of a spherical bearing} \label{sec-spheres}

This section will focus on the case where the bounding surfaces are spheres or parts of spheres. This is the case, for example, 
for the femoral head, the acetabular cup in a hip implant, or a ball-and-socket joint. For the sake of clarity, we use the term ``sphere'', but the present analysis can be extended to surfaces that can be described in spherical coordinates by $r=r(\varphi, \theta)$, where $r$ denotes the distance from the coordinate origin.

\subsection{Reynolds equation for spherical bearings}

Let us parametrize the inner sphere as follows
\begin{align}
\vec{X}(\xi_1,\xi_2, t) =
&\, (c_1(t),c_2(t),c_3(t)) + R(\sin\xi_1\cos\xi_2,\sin \xi_1\sin\xi_2,\cos\xi_1), \nonumber \\
&\, (\xi_1,\xi_2)\in D=[0,\pi]\times [0,2\pi]. \label{paramet_esf}
\end{align}

\begin{figure}[htbp]
\begin{center}
\includegraphics[width=6cm]{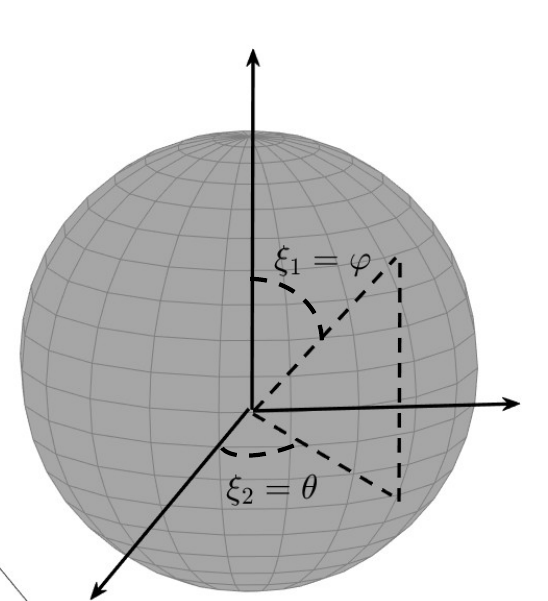}
\caption{Coordinates $(\xi_1,\xi_2)$ used in the parametrization \eqref{paramet_esf}}
\label{Coordenadas-esferas}
\end{center}
\end{figure}

The parameters $\xi_1$, $\xi_2$ correspond to the inclination or polar angle ($\xi_1=\varphi$) and the azimuthal angle ($\xi_2 =\theta$), respectively (see Figure \ref{Coordenadas-esferas}), and the center of the inner sphere is located at the point $(c_1(t),c_2(t),c_3(t))$ at each instant.

The film thickness between the two spheres takes the form:
\begin{equation}
 h(\xi_1,\xi_2,t)=c_0-\sin\xi_1(c_1(t)\cos \xi_2+c_2(t)\sin \xi_2)-c_3(t)\cos \xi_1 \label{hee}
\end{equation} 
where $R + c_0$ is the radius of the outer sphere, which is centered at the origin. We assume that $c_0 > \|\vec c(t)\|$ for all $t$, which ensures that the two spheres do not touch.

\begin{remark} \label{remark-h-spheres}
The outer sphere can be parametrized by 
\begin{equation}
\vec{X}_{out}(\xi_1,\xi_2,t)=
(R+c_0)(\sin\xi_1\cos\xi_2,\sin \xi_1\sin\xi_2,\cos\xi_1),
\end{equation}
and, from \eqref{eq-2-cv}, we can deduce that 
\begin{equation}
h(\xi_1,\xi_2,t)= \left ( \vec{X}_{out}(\xi_1,\xi_2,t) - 
\vec{X}(\xi_1,\xi_2,t) \right ) \cdot \vec{N}(\xi_1,\xi_2,t) 
\label{eq-h-esfera}
\end{equation}
where $\vec{N}=\vec{a}_3$ is given by \eqref{base_a3e}, it is a first-order approximation of $h$. Substituting the parametrizations of the two spheres into \eqref{eq-h-esfera} yields \eqref{hee}.
\end{remark} 

We now compute  the basis vectors from \eqref{base_a1}-\eqref{base_a3}, leading to
\begin{eqnarray}
 \vec{a}_1(\xi_1,\xi_2,t)&=&R(\cos\xi_1\cos\xi_2,\cos \xi_1\sin\xi_2,-\sin\xi_1) \label{base_a1e} \\
 \vec{a}_2(\xi_1,\xi_2,t)&=&R(-\sin\xi_1\sin\xi_2,\sin \xi_1\cos\xi_2,0)\\
 \vec{a}_3(\xi_1,\xi_2,t)&=& (\sin\xi_1\cos\xi_2,\sin \xi_1\sin\xi_2,\cos\xi_1) \label{base_a3e}
\end{eqnarray}

The coefficients introduced in \eqref{A0}--\eqref{M} and \eqref{eq-FF-1}--\eqref{eq-FF-2} read 
\begin{align}
&E = R^2, \quad F=0, \quad G= R^2\sin^2 \xi_1, \quad e = -R, \quad f=0, \quad g= -R\sin^2\xi_1, \\
&A^0 = R^4\sin^2 \xi_1, \quad A^1 = 2R^3\sin^2 \xi_1, \quad M=\begin{pmatrix} 
R^2\sin^2 \xi_1 & 0 \\ 0 & R^2
\end{pmatrix}.
\end{align}

Using these expressions, equation \eqref{Reynolds_gen} results in:
\begin{eqnarray}
&&%
\hspace*{-0.9cm}
\dfrac{1}{R^2 \sin\xi_1} \dfrac{\partial}{\partial \xi_1}\left (
h^{3}\sin\xi_1 \dfrac{\partial p}{\partial \xi_1}  \right )+\dfrac{1}{R^2 \sin\xi_1} \dfrac{\partial}{\partial \xi_2}\left (
\dfrac{h^{3} }{ \sin\xi_1}  \dfrac{\partial p}{\partial \xi_2}   \right ) =12\mu
\dfrac{\partial h}{\partial t} 
\nonumber
\\
&&%
\hspace*{-0.5cm}%
{} - 6\mu \nabla h\cdot (\vec{W}-\vec{V}) +
\dfrac{6\mu h}{\sin\xi_1} \operatorname{div} (\sin\xi_1(\vec{W} +
\vec{V}))
\label{Reynolds_esf1}
\end{eqnarray}

\begin{remark}
As mentioned previously in Remark \ref{remark-1}, the term 
\begin{equation}
12\mu\frac{h A^1}{A^0}\left ( \frac{\partial \vec{X}}{\partial t} \cdot \vec{a}_3 \right ) = \frac{24\mu h}{R}\left ( (c_1'(t), 
c_2'(t), c_3'(t) ) \cdot \vec{a}_3 \right ) 
\end{equation}
has been neglected in \eqref{Reynolds_esf1}. Accordingly, $u_3$ has been set to zero in \eqref{u30_lube}.
\end{remark}

Let us suppose that the outer sphere is fixed, while the inner sphere rotates with angular velocity $\vec{\omega}$. Then:
\begin{eqnarray}
\vec{W}&=&\vec{0} \label{W0esf}
\\
\vec{V}&=&\vec{\omega} \times R\vec{N}= (-\omega_1 \sin\xi_2+\omega_2\cos\xi_2)\vec{a}_1\nonumber\\
&&+\left(\omega_3-\omega_1\dfrac{\cos\xi_1\cos \xi_2}{\sin\xi_1}-\omega_2 \dfrac{\cos\xi_1 \sin\xi_2}{\sin\xi_1}\right)\vec{a}_2 \label{Vesf}
\end{eqnarray}
hence, the corresponding velocity components are 
\begin{eqnarray}
V_1&=& -\omega_1 \sin\xi_2+\omega_2\cos\xi_2   \label{cc_u10_xi3_0e}\\
V_2&=& \omega_3-\omega_1\dfrac{\cos\xi_1\cos \xi_2}{\sin\xi_1}-\omega_2 \dfrac{\cos\xi_1 \sin\xi_2}{\sin\xi_1} \label{cc_u20_xi3_0e}\\
W_k&=& 0 \label{W012e}\quad (k=1,2) 
\end{eqnarray}

Taking into account \eqref{cc_u10_xi3_0e}-\eqref{W012e}, a straightforward calculation shows that $\operatorname{div} (\sin\xi_1
\vec{V}) = 0$, and then equation \eqref{Reynolds_esf1} yields:
\begin{eqnarray}
&&%
\hspace*{-0.9cm}
\dfrac{\partial}{\partial \xi_1} \left( h^3\sin\xi_1 \dfrac{
\partial p}{\partial \xi_1}\right) +  \dfrac{1}{\sin\xi_1}\dfrac{\partial}{\partial \xi_2} \left(h^3 \dfrac{
\partial p}{\partial \xi_2}\right) 
{}=12\mu R^2 \sin\xi_1\dfrac{\partial h}{\partial t}  + 6\mu R^2 \sin\xi_1\nabla h\cdot \vec{V}\label{Reynolds_esfer}
\end{eqnarray}

Equation \eqref{Reynolds_esfer} is identical to equation (B2) in \cite{GoenkaBooker1980}.
It also corresponds to equation (25) of \cite{Meyer2003}, as well as to equation (2) proposed in \cite{Jin2006} (except for the absence of the term $\dfrac{\partial h}{\partial t}$ in the last one). Additionally, it coincides with equation (5) in \cite{KimJangHa2012}, provided that either $V_1=0$ or $\dfrac{\partial h}{\partial \xi_1} = 0$.

We arrive at the following approximation for the velocities:
\begin{eqnarray}
&&\hspace*{-0.2cm} u_1 =\dfrac{h^2 (\xi_3^2-\xi_3)}{2\mu
R^2 } \dfrac{
\partial p}{\partial \xi_1}+(\xi_3-1)( \omega_1 \sin\xi_2-\omega_2\cos\xi_2  )  \label{u1_0_lube}\\
&&\hspace*{-0.2cm}
 u_2=\dfrac{h^2 (\xi_3^2-\xi_3)}{2\mu R^2 \sin^2\xi_1}\dfrac{
\partial p}{\partial \xi_2}+(1-\xi_3)\left( \omega_3-\omega_1\dfrac{\cos\xi_1\cos \xi_2}{\sin\xi_1}-\omega_2 \dfrac{\cos\xi_1 \sin\xi_2}{\sin\xi_1} \right)\label{u2_0_lube}
\\
&&\hspace*{-0.2cm}u_3 = {0}
\label{u30_lube}
\end{eqnarray}

Consequently
\begin{align}
\vec{u}&=\left( \dfrac{h^2 (\xi_3^2-\xi_3)}{2\mu
R } \dfrac{
\partial p}{\partial \xi_1}+R(\xi_3-1)( \omega_1 \sin\xi_2-\omega_2\cos\xi_2  ) \right)(\cos\xi_1\cos\xi_2,\cos \xi_1\sin\xi_2,-\sin\xi_1)\nonumber\\
&+\left( \dfrac{h^2 (\xi_3^2-\xi_3)}{2\mu R \sin\xi_1}\dfrac{
\partial p}{\partial \xi_2}+R(1-\xi_3)\left( \omega_3 \sin\xi_1 -\omega_1\cos\xi_1\cos \xi_2-\omega_2 \cos\xi_1 \sin\xi_2 \right)\right)(-\sin\xi_2,\cos\xi_2,0)
\end{align}

\subsection{About boundary conditions and geometric singularity} \label{sub-sec-6-2}

\begin{figure}[htbp]
\begin{center}
\includegraphics[width=12cm]{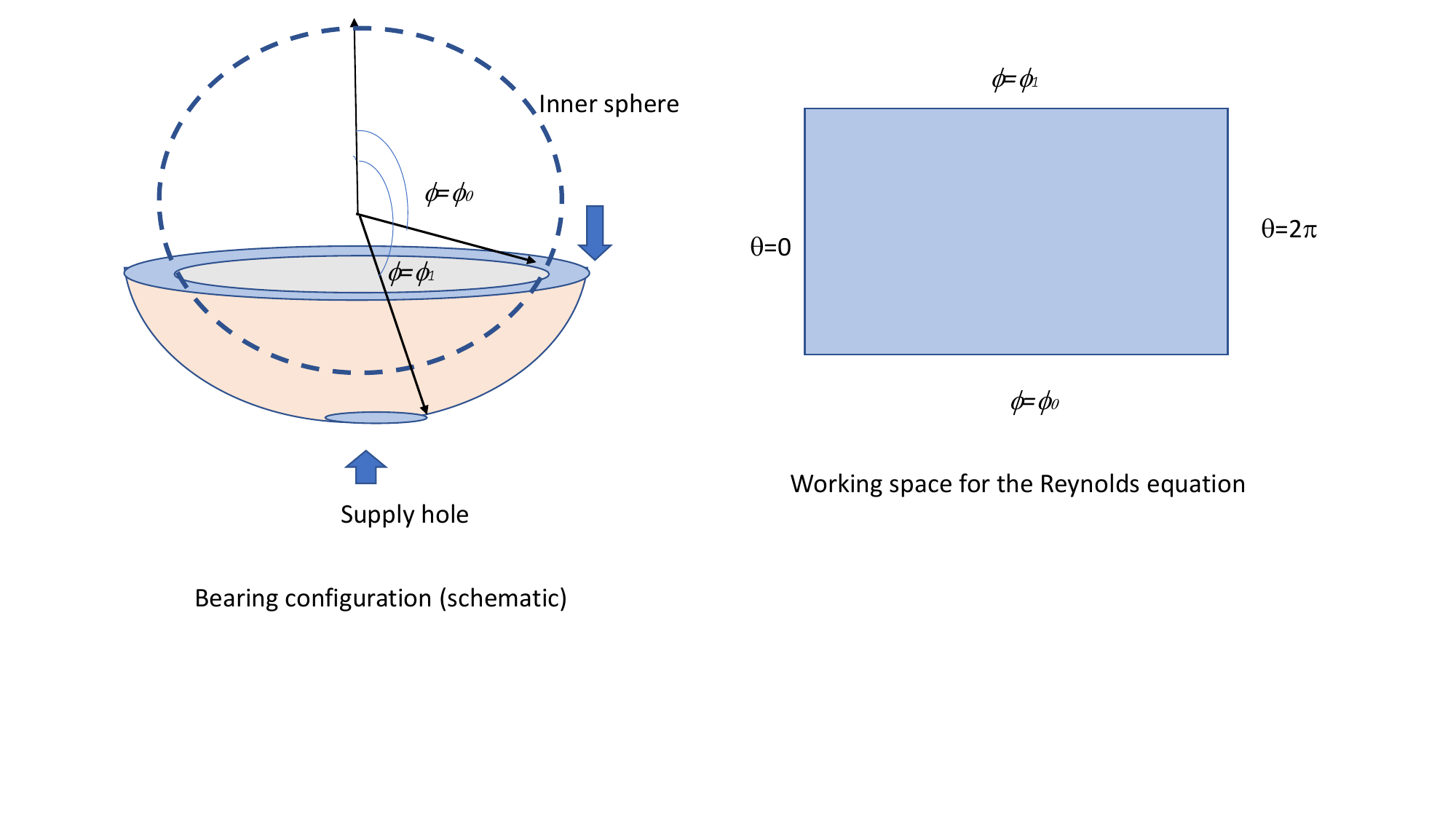}
\caption{Spherical bearing}
\label{Spherical-bearing-example}
\end{center}
\end{figure}

Similar to the case of the conical bearing, the coefficients of the Reynolds equation \eqref{Reynolds_esfer} are singular at $\xi_1=0$ and at $\xi_1=\pi$. However, in the most common configurations of spherical bearings, the outer sphere covers an angular region of less than $180^\circ$ of the inner sphere (see Figure \ref{Spherical-bearing-example}). Furthermore, the presence of one or more supply holes may provide additional flexibility in choosing the coordinate system. Thus, it is almost always possible to define the coordinate system such that the singularities lie outside the solution domain of equation \eqref{Reynolds_esfer}. Consequently, equation \eqref{Reynolds_esfer}, subject to Dirichlet boundary conditions (or to Neumann conditions satisfying a compatibility condition, in which case the pressure is determined up to an additive constant), is a well-posed problem.

Nevertheless, in some situations, bearings are designed with a highly enclosing spherical cap to prevent any risk of the inner sphere being extracted. Under these circumstances, one of the singularities cannot be avoided. A typical example is shown in Figure \ref{Spherical-bearing-example}, where the cap covers the entire inner sphere, except for the supply hole at which a prescribed pressure $p_a$ is imposed (see \eqref{eq-Reynolds-spheric-ap-2}). In this situation, the coordinate system can be chosen so that one of the singularities ($\xi_1=\pi$) is located at the center of a supply hole whose boundary is $\xi_1=a$, while the other singularity ($\xi_1=0$) lies on the boundary of the domain
\begin{equation}
D_a = (0, a) \times(0, 2\pi), \quad \textrm{with } 0 < a < \pi,
\end{equation}
in which the Reynolds equation \eqref{Reynolds_esfer} is considered.

Let us suppose that the value of the pressure $p$ is known on the boundary of the supply hole:
\begin{equation}
p(a,\xi_2, t) = p_a(\xi_2), \quad \xi_2 \in (0, 2\pi).
\label{eq-Reynolds-spheric-ap-2}
\end{equation}

Without loss of generality, we can take $p_a = 0$ (see Remark \ref{remark-pa} for the case $p_a \ne 0$). 

We also impose the natural periodic boundary conditions verified for a smooth solution of \eqref{Reynolds_esfer}: 
\begin{align}
&p(\xi_1, 0, t) = p(\xi_1, 2\pi, t), \quad \xi_1 \in (0, a),  \label{eq-Reynolds-spheric-ccp}\\
&\frac{\partial p}{\partial \xi_2}(\xi_1, 0, t) = \frac{\partial p}{\partial \xi_2}(\xi_1, 2\pi, t), \quad \xi_1 \in (0, a).  \label{eq-Reynolds-spheric-ccp2} 
\end{align}

Since the segment $\xi_1 = 0, \, 0 < \xi_2 < 2\pi$, corresponds to a single point in the physical domain, we must have:
\begin{equation}
p(0, \xi_2, t) = p_*(t) \label{eq-p-*} 
\end{equation}
where $p_*: \mathbb{R} \rightarrow \mathbb{R}$ is unknown.

Finally, we require the solution $p$ of \eqref{Reynolds_esfer}, satisfying conditions \eqref{eq-Reynolds-spheric-ap-2}–\eqref{eq-p-*}, also fulfill the following equality: 
\begin{equation}
\int_{0}^{2\pi} h^3(\xi_1, \xi_2, t) \frac{\partial p}{\partial \xi_1}(\xi_1, \xi_2, t) \sin \xi_1 \, d\xi_2 = 0 \quad \text{on } \xi_1 = 0. 
\label{eq-hyp-smooth}
\end{equation}

It is worth noting that condition \eqref{eq-hyp-smooth} holds whenever $p$ is smooth, since the factor $\sin \xi_1$ vanishes at $\xi_1=0$.

\subsection{A first variational formulation} \label{sub-sec-new-6-3}

There are various ways to obtain a weak formulation of the Reynolds equation \eqref{Reynolds_esfer}, taking into account the geometric  singularity at $\xi_1 = 0$. The first approach is quite natural, introducing a weighted Sobolev space in the physical variables $(\xi_1, \xi_2)$.

A second formulation which is more convenient for studying the properties of the weak solution, will be introduced in Subsection \ref{sub-sec-new-6-4}.

Let us remark that the variable $t$, which is introduced in the definition of the gap $h$ (see \eqref{hee}), acts as a parameter, so the problem \eqref{Reynolds_esfer} can be considered quasi-static.

Multiplying \eqref{Reynolds_esfer} by a smooth periodic function $q(\xi_1, \xi_2)$ that vanishes at $\xi_1 = a$, applying Green's formula, we get, using \eqref{eq-Reynolds-spheric-ap-2}-\eqref{eq-hyp-smooth}:

\begin{align}
&\int_{D_a} h^3 \left [ \dfrac{\partial p}{\partial \xi_1} \dfrac{ \partial q}{\partial \xi_1} + 
\dfrac{1}{\sin^2\xi_1} \dfrac{\partial p}{\partial \xi_2} 
\dfrac{\partial q}{\partial \xi_2} \right ] \sin\xi_1\, d\xi_1d\xi_2 \nonumber \\
&\quad = - \int_{D_a} \left [ 12\mu R^2 \dfrac{\partial h}{\partial t}  + 6\mu R^2 \nabla h\cdot \vec{V}
\right ] q \sin\xi_1\, d\xi_1d\xi_2, 
\label{eq-var-Reynolds-spherics-1}
\end{align}

To provide a rigorous interpretation of \eqref{eq-var-Reynolds-spherics-1}, we introduce the following norms and function spaces:
\begin{align}
&\left | q \right |_0 = \left ( 
\int_{D_a} q^2 \sin\xi_1\, d\xi_1d\xi_2
\right )^{1/2}, \\
&\left \| q \right \|_H = \left ( 
\left | q \right |_0^2 + \left | q \right |_H^2 
\right )^{1/2},
\end{align}
where 
\begin{equation}
\left | q \right |_H = \left ( 
\int_{D_a} \left [ \left ( \dfrac{\partial q}{\partial \xi_1} 
\right )^2 + 
\dfrac{1}{\sin^2\xi_1} \left ( \dfrac{\partial q}{\partial \xi_2} \right )^2 
\right ] \sin\xi_1\, d\xi_1d\xi_2
\right )^{1/2}
\end{equation}
and 
\begin{align}
\mathcal{H} &= \left \{ q \in C^\infty(D_a) / 
q \textrm{ is } 2\pi-\textrm{periodic in } \xi_2, \right . \nonumber \\
&\qquad \left . q=0 \textrm{ in a neighborhood of } \xi_1=0
\right \} \\
\mathcal{H}_0 &= \left \{ q \in \mathcal{H} / 
q(a, \xi_2)=0 \right \} \\
H &= \textrm{closure of } \mathcal{H} \textrm{ for the norm } \| \cdot \|_H \\
H_0 &= \textrm{closure of } \mathcal{H}_0 \textrm{ for the norm } \| \cdot \|_H
\end{align}

Then, problem \eqref{Reynolds_esfer} subject to conditions \eqref{eq-Reynolds-spheric-ap-2}-\eqref{eq-hyp-smooth} can be formulated as follows: 
\begin{equation}
\textrm{Find}\ p \in H_0, \ \textrm{such that}\ 
a(p,q) = l(q), \  
\forall\,  q \in H_0 \label{eq-var-abs} 
\end{equation}
where
\begin{align}
&a(p,q) = \int_{D_a} h^3 \left [ \dfrac{\partial p}{\partial \xi_1} \dfrac{ \partial q}{\partial \xi_1} + 
\dfrac{1}{\sin^2\xi_1} \dfrac{\partial p}{\partial \xi_2} 
\dfrac{\partial q}{\partial \xi_2} \right ] \sin\xi_1\, d\xi_1d\xi_2, \\
&l(q) = - \int_{D_a} \left [ 12\mu R^2 \dfrac{\partial h}{\partial t}  + 6\mu R^2 \nabla h\cdot \vec{V}
\right ] q \sin\xi_1\, d\xi_1d\xi_2. \label{operador_l}
\end{align}

\begin{theorem} \label{theorem-1} 
Suppose that 
\begin{equation}
h \in L^\infty(D_a), \quad \hat{G} \in L^\infty(D_a), \label{eq-hyp-th-1}
\end{equation}
where 
\begin{equation}
\hat{G}(\xi_1, \xi_2) = - \left ( 12\mu R^2 \dfrac{\partial h}{\partial t}  + 6\mu R^2 \nabla h\cdot \vec{V} \right ).
\end{equation}

Then, the problem \eqref{eq-var-abs} has a unique solution. 
\end{theorem}
\begin{proof}
Throughout the proof, $k_i$ will denote positive constants depending on the data ($h, a, R, \mu, \vec{V}$).
From \eqref{he}, \eqref{hee} and \eqref{eq-hyp-th-1}, we deduce the existence of two positive constants, $k_1>0$ and $k_2>0$, such that
\begin{equation}
    k_1 \leq h \leq k_2 \label{eq-bound-h}
\end{equation}
and, consequently
\begin{equation}
    k_1^3 \left | q \right |_H^2 \leq a(q,q) \leq k_2^3 \left | q \right |_H^2 \label{eq-a-semi-norm}
\end{equation}

Furthermore, the following estimates hold
\begin{align}
&\left | a(p,q) \right | \leq k_3 \left | p \right |_H 
\left | q \right |_H \leq k_3 \left \| p \right \|_H 
\left \| q \right \|_H, \label{eq-a-cont} \\ 
&\left | l(q) \right | \leq k_4 \left | q \right |_0 
\leq k_4 \left \| q \right \|_H, \label{eq-l-cont} 
\end{align}
for some positive constants $k_3 >0$ and $k_4 >0$. 

The result now follows from \eqref{eq-a-semi-norm}-\eqref{eq-l-cont}, Lemma~\ref{th-ineq-H} in Appendix~\ref{appendix-A}, and the Lax--Milgram theorem.
\end{proof}

\begin{remark} \label{remark-pa}
If $p_a \ne 0$, and there exists a function $\hat{p}$ such that 
\begin{equation}
\hat{p} \in H, \quad 
\hat{p} = p_a \textrm{ on } \xi_1 = a, \label{eq-var-c-d}
\end{equation}
then it is sufficient to consider the problem 
\begin{equation}
\textrm{Find}\ p - \hat{p} \in H_0, \ \textrm{such that} \ 
a(p,q) = l(q), \  
\forall\,  q \in H_0 \label{eq-var-abs-bis} 
\end{equation} 
instead of \eqref{eq-var-abs}.
\end{remark} 

\subsection{A second variational formulation} \label{sub-sec-new-6-4}
The weights $\sin \xi_1$ and $\frac{1}{\sin \xi_1}$ do not satisfy the $A_2$-Muckenhoupt condition (see \cite{Muckenhoupt1972}). Therefore, the usual regularity results for the solution of \eqref{eq-var-abs} cannot be applied to establish the boundary conditions \eqref{eq-Reynolds-spheric-ccp}--\eqref{eq-hyp-smooth} (see \cite{Fabes1982}). However, after a suitable change of variables, problem \eqref{eq-var-abs} can be rewritten in a classical Sobolev space, allowing the De Giorgi--Nash--Moser theorem to be applied to recover the required boundary conditions.

Let $X = \xi_1 \cos \xi_2$, $Y = \xi_1 \sin \xi_2$, and let us denote: 
\begin{equation}
\tilde{q} = T(q) \quad \text{with} \quad q(\xi_1, \xi_2) = \tilde{q}(\xi_1 \cos \xi_2, \xi_1 \sin \xi_2),
\end{equation}
equation \eqref{eq-var-abs} becomes formally, 
\begin{equation}
\int_{C_a} \hat{M} \nabla T(p) \cdot \nabla T(q) \, dXdY = \int_{C_a} \tilde{G} T(q) \, dXdY \label{eq-f-var-T-1}
\end{equation} 
where $C_a$ is the circle of center $(0,0)$ and radius $a$, 
\begin{equation}
\nabla T(q) = \nabla \tilde{q} = \left( \frac{\partial \tilde{q}}{\partial X}, \frac{\partial \tilde{q}}{\partial Y} \right)
\end{equation}
\begin{equation}
\hat{M} = \begin{pmatrix}
\hat{\alpha} \cos^2 \xi_2 + \hat{\beta} \sin^2 \xi_2 & (\hat{\alpha} - \hat{\beta}) \sin \xi_2 \cos \xi_2 \\
(\hat{\alpha} - \hat{\beta}) \sin \xi_2 \cos \xi_2 & \hat{\alpha} \sin^2 \xi_2 + \hat{\beta} \cos^2 \xi_2
\end{pmatrix}
\end{equation}
and 
\begin{equation}
\hat{\alpha} = h^3 \frac{\sin \xi_1}{\xi_1}, \quad \hat{\beta} = h^3 \frac{\xi_1}{\sin \xi_1}, \quad \tilde{G} = \frac{\sin \xi_1}{\xi_1} \hat{G}
\end{equation}

\begin{remark}
Since $dXdY=\xi_1\,d\xi_1d\xi_2$ (the Jacobian of $(\xi_1,\xi_2)\mapsto(X,Y)$ is $\xi_1$, which does not vanish away from the origin), $T$ is well defined and invertible from $\mathcal{H}_0$ onto a subspace of $H_0^1(C_a)$. Moreover, from \eqref{eq-bound-h}-\eqref{eq-a-semi-norm} and Lemma~\ref{th-ineq-H} in Appendix~\ref{appendix-A}, we deduce the existence of two constants $k_5>0$, $k_6>0$, such that 
\begin{equation}
k_5 \|q\|_H^2 \le \|\tilde{q}\|_{H_0^1(C_a)}^2 = \int_{C_a} \left [ \left ( \frac{\partial \tilde{q}}{\partial X} \right )^2 + \left ( \frac{\partial \tilde{q}}{\partial Y} \right )^2 \right ] dXdY\le k_6 \|q\|_H^2
\end{equation}

Consequently, the closures of $T(\mathcal{H}_0)$ and $T(H_0)$ in $H_0^1(C_a)$ coincide. By a density argument and the Bounded Linear Transformation theorem (extension-by-continuity theorem for a bounded linear operator), $T$ admits a unique continuous extension, also denoted $T$, from $H_0$ onto $H_0^1(C_a)$. Hence, \eqref{eq-f-var-T-1} is valid, not only for $p$ and $q$ in $\mathcal{H}_0$, but also for $p$ and $q$ in $H_0$.
\end{remark}

\begin{theorem} \label{new-theorem-2}
Let us assume that \eqref{eq-hyp-th-1} holds.
Then the problem 
\begin{equation}
P \in H_0^1(C_a), \quad 
\int_{C_a} \hat{M} \nabla P \cdot \nabla Q \, dXdY = \int_{C_a} \tilde{G} Q \, dXdY, \quad \forall Q \in H_0^1(C_a),  \label{eq-f-var-T-2}
\end{equation}
has a unique solution. Moreover, $P \in C^{0, \alpha}(C_a)$ for some $\alpha > 0$. 
\end{theorem}
\begin{proof}
Since $0 < \frac{\sin a}{a} \le \frac{\sin \xi_1}{\xi_1} \le 1$ for all $0 \le \xi_1 \le a < \pi$, the entries of $\hat{M}$ and the function $\tilde{G}$ are bounded. Moreover, the following ellipticity estimates hold:
\begin{equation}
\min(h^3) \frac{\sin a}{a} |\vec{e}|^2 \le \hat{M} \vec{e} \cdot \vec{e} \le \max(h^3) \frac{a}{\sin a} |\vec{e}|^2, \quad \forall \vec{e} \in \mathbb{R}^2.
\end{equation}

Since the test functions vanish on the boundary of $C_a$, the Poincaré inequality, together with the Lax--Milgram theorem, guarantees the existence and uniqueness of the solution.

The H\"older continuity of the solution follows from the De Giorgi--Nash--Moser theorem (see \cite{Gilbarg-Trudinger}, Chapter 8, theorems 8.22 and 8.24). It is worth noting that, since $\hat{M}$ is not necessarily continuous at $X=Y=0$, $H^2$ regularity cannot in general be guaranteed.
\end{proof}

\begin{theorem} \label{new-theorem-3}
Let us assume that \eqref{eq-hyp-th-1} holds and let $p$ be the unique solution of \eqref{eq-var-abs}. Then $P=T(p)$ is the unique solution of \eqref{eq-f-var-T-2}. 
\end{theorem}
\begin{proof}
Let $\tilde{q} \in H_0^1(C_a)$. As a point has zero capacity in $\mathbb{R}^2$, it is possible to approximate $\tilde{q}$ by a sequence of smooth functions $\tilde{q}_n$ with zero value in a neighborhood of $(0,0)$. For example, $\tilde{q}_n(X,Y) = \eta_n(X,Y)\tilde{q}(X,Y)$ with 
\begin{equation}
\eta_n(X,Y) = \left \{ 
\begin{array}{lcl}
0 &\textrm{if} & \sqrt{X^2+Y^2} \le \frac{1}{n} \\
\frac{2 \ln\left ( n \sqrt{X^2+Y^2}\right )}{\ln n} &\textrm{if} & \frac{1}{n} \le \sqrt{X^2+Y^2} \le \frac{1}{\sqrt{n}} \\ 
1 &\textrm{if} & \sqrt{X^2+Y^2} \ge \frac{1}{\sqrt{n}}
\end{array} \right .
\end{equation}
gives us a sequence in $H_0^1(C_a)$ that can be regularized, since $C^\infty_c(C_a)$ ($C^\infty$ functions with compact support). Then $q_n = T^{-1}(\tilde{q}_n) \in H_0$ and we can use it as test function in \eqref{eq-var-abs}, so 
\begin{equation}
a(p, q_n) = l(q_n)
\end{equation}
which can be rewritten 
\begin{equation}
\int_{C_a} \hat{M} \nabla T(p) \cdot \nabla \tilde{q}_n \, dXdY = \int_{C_a} \tilde{G} \tilde{q}_n \, dXdY 
\end{equation}

Passing to the limit, we obtain 
\begin{equation}
\int_{C_a} \hat{M} \nabla T(p) \cdot \nabla \tilde{q} \, dXdY = \int_{C_a} \tilde{G} \tilde{q} \, dXdY 
\end{equation}
which is exactly \eqref{eq-f-var-T-2}.
\end{proof}

\begin{theorem} \label{new-theorem-4}
The solution $p$ of \eqref{eq-var-abs} satisfies \eqref{eq-Reynolds-spheric-ccp}-\eqref{eq-hyp-smooth}.
\end{theorem}
\begin{proof}
From Theorems \ref{new-theorem-2} and \ref{new-theorem-3}, we know that 
$P = T(p) \in C^{0, \alpha}(C_a)$. Therefore, 
\begin{equation}
\left | P(X, Y) - P(0,0) \right | \le C \left ( X^2 + Y^2 \right )^{\alpha/2} 
\end{equation}
and hence
\begin{equation}
\left | p(\xi_1, \xi_2) - P(0,0) \right | \le C \xi_1^\alpha
\end{equation}

Consequently, \eqref{eq-p-*} holds with $p_* = P(0,0)$.

The periodicity conditions \eqref{eq-Reynolds-spheric-ccp}-\eqref{eq-Reynolds-spheric-ccp2} follow immediately from the fact that $\xi_2=0$ and $\xi_2=2\pi$ represent the same point in the $(X,Y)$-plane. 

To prove \eqref{eq-hyp-smooth}, let us define 
\begin{equation}
m(\xi_1) = \int_0^{2\pi} h^3 \frac{\partial p}{\partial \xi_1} \sin \xi_1\, d\xi_2 \label{eq-def-m}
\end{equation}

From the definition of $H_0$ and the hypothesis regarding $h$ in \eqref{eq-hyp-th-1}, we deduce that 
\begin{equation}
m \in L^2(0, a) \label{eq-m-L2}
\end{equation}

Taking a test function of the form $q=q(\xi_1) \in C_c^\infty(0,a)$ ($C^\infty$ functions with compact support in $(0,a)$), in \eqref{eq-var-abs}, we obtain 
\begin{equation}
\int_{D_a} h^3 \frac{\partial p}{\partial \xi_1} \frac{\partial q}{\partial \xi_1} \sin \xi_1 \, d\xi_1d\xi_2 = 
\int_{D_a} \hat{G} q \sin \xi_1 \, d\xi_1d\xi_2 
\end{equation} 
and we deduce that 
\begin{equation}
\int_0^a m\, \frac{\partial q}{\partial \xi_1}\, d\xi_1 = 
\int_0^a \bar{G} q \sin \xi_1 \, d\xi_1 \label{eq-fv-m}
\end{equation}
where 
\begin{equation}
\bar{G} = \int_0^{2\pi} \hat{G}\, d\xi_2
\end{equation}

Equation \eqref{eq-fv-m} implies that 
\begin{equation}
m' = - \bar{G} \sin \xi_1 
\end{equation}
and then 
\begin{equation}
\left | m'(\xi_1) \right | \le \left | \bar{G}(\xi_1) \right | \xi_1 
\label{eq-bound-dm}
\end{equation}

It follows from \eqref{eq-hyp-th-1}, \eqref{eq-m-L2} and \eqref{eq-bound-dm} that 
\begin{equation}
m \in H^1(0,a) \label{eq-m-H1}
\end{equation}
and the following limit exists 
\begin{equation}
L = \lim_{\xi_1 \to 0} m(\xi_1)
\end{equation}

It remains to show that $L=0$. Let us assume, by contradiction, that $L \ne 0$. Using Cauchy-Schwarz inequality we get:
\begin{equation*}
\frac{m^2(\xi_1)}{\sin \xi_1} \le \frac{2\pi}{\sin \xi_1} \int_{0}^{2\pi} \left( h^3 \sin \xi_1 \frac{\partial p}{\partial \xi_1} \right)^2 d\xi_2 \le 2\pi \, \int_{0}^{2\pi} h^6\left(\frac{\partial p}{\partial \xi_1}\right)^2 \sin \xi_1 d\xi_2
\end{equation*}

Integration with respect to $\xi_1$ yields
\begin{equation*}
\int_{0}^{a} \frac{m^2(\xi_1)}{\sin \xi_1} \, d\xi_1 \le 2\pi \, \| h \|_{L^\infty}^6 \|p\|_H^2 < \infty
\end{equation*}

As $m(\xi_1)$ is continuous and the integral of $\frac{1}{\sin \xi_1}$ diverges near $0$, the left-hand side would be infinite, a contradiction. Hence $L=0$.
\end{proof}

\subsection{Some numerical examples} \label{sub-sec-6-5}

In this subsection, we present some numerical examples for solving \eqref{eq-var-abs} using FreeFem++ (see \cite{FreeFem}). 

In the first two cases (\ref{case-7} and \ref{case-7-b}), 
we solve \eqref{eq-var-abs} with different boundary conditions at the single supply hole located at $\xi_1 = a$. In the first case (\ref{case-7}), we impose a constant pressure, whereas in the second case (\ref{case-7-b}), we impose a non-constant pressure. In both cases, we observe that, at $\xi_1=0$, the pressure is constant and $\displaystyle \int_0^{2\pi}h^3\, \dfrac{\partial p}{\partial \xi_1}(\xi_1, \cdot)\sin(\xi_1)\,d\xi_2 = 0$, as proved in Theorem~\ref{new-theorem-4}. 

In the following two cases, (\ref{case-1-n} and \ref{case-2-n}), we introduce a second supply hole at $\xi_1=\varphi_0$ and study the behavior of the solution as $\varphi_0 \to 0$. To this end, the computation is performed in $D_{\varphi_0, a}=(\varphi_0,a)\times (0,2\pi)$ instead of $D_a =(0,a)\times (0,2\pi)$ as in \eqref{eq-var-abs}. We impose the Dirichlet condition $p=0$ on $\xi_1=\varphi_0$ in example \ref{case-1-n}, and $p=100$ on $\xi_1=\varphi_0$ in example \ref{case-2-n}.

In these two examples, we observe that the pressure prescribed at $\xi_1=\varphi_0$ remains unchanged as $\varphi_0 \to 0$. Since this value can be chosen arbitrarily, the solution of \eqref{eq-var-abs} is not, in general, the limit of the solutions to the two-supply-hole problem as the radius of one of the holes tends to zero. This highlights the importance of solving the singular case \ref{case-7} directly, rather than approximating it by the limit of non-singular problems, such as those considered in \ref{case-1-n} and \ref{case-2-n}.

\newcounter{contadorCaso} 
\setcounter{contadorCaso}{0}
\stepcounter{contadorCaso}

\subsubsection{Case \arabic{contadorCaso}} \label{case-7}

In this first case, we solve equation \eqref{eq-var-abs} with the following parameter values:

\begin{align}
&R=1, \quad c_0 = 0.1, \quad c_1=0, \quad c_2=0.09, \quad c_3=0, 
\label{eq-p-c-1-1} \\
&\omega_1 = \omega_2 = 0, \quad \omega_3 = 1, \label{eq-p-c-1-2} \\
&\mu = 1, a=\pi-0.1, \label{eq-p-c-1-3} \\
&p_a=0 \quad  \text{on}\ \xi_1=a. \label{eq-p-c-1-4}
\end{align}

\begin{figure}[htbp]
\begin{center}
\includegraphics[width=12cm]{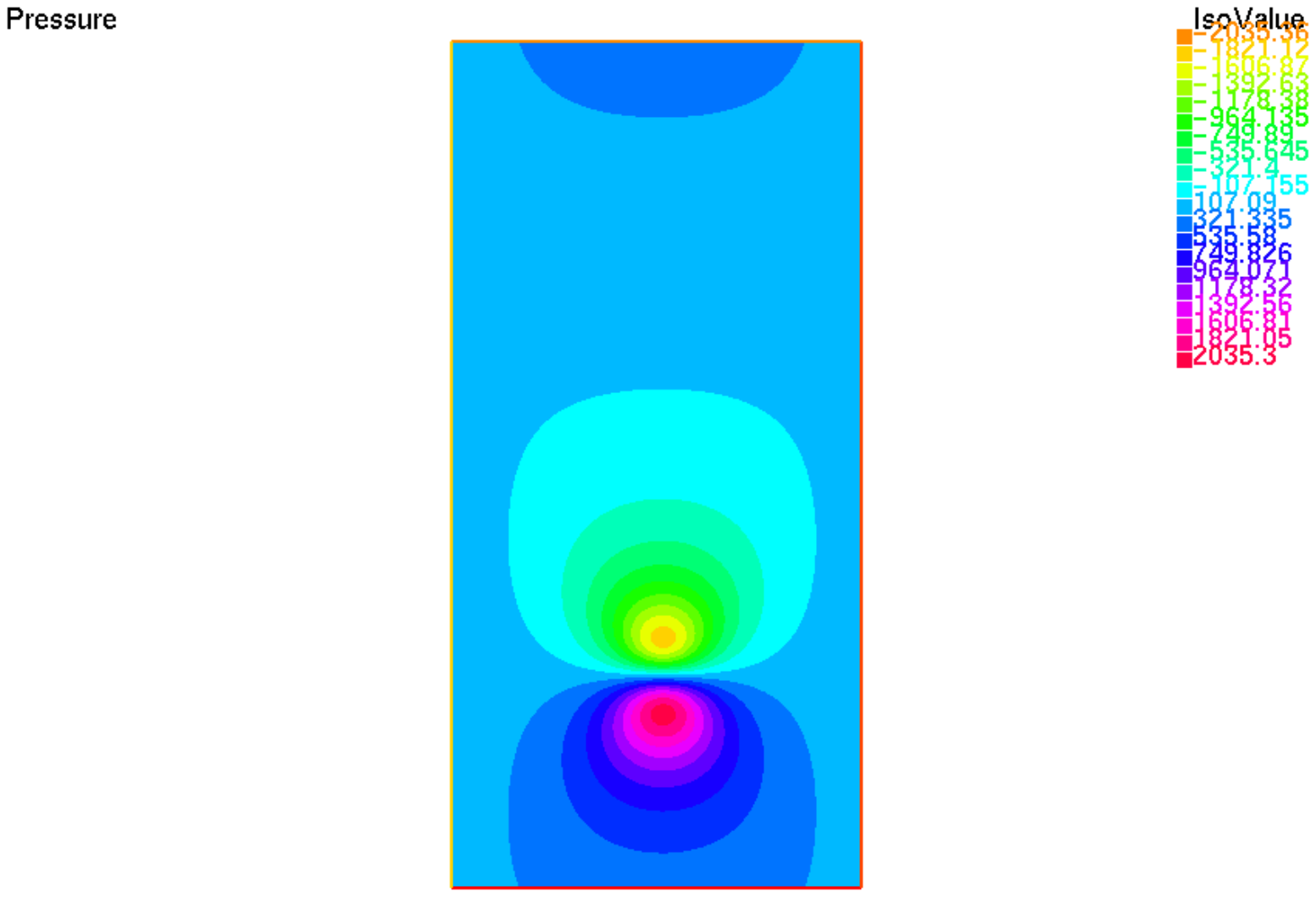}
\caption{Pressure distribution in example \ref{case-7}.}
\label{fig-Presion-7}
\end{center}
\end{figure}

\begin{figure}[htbp]
\begin{center}
\includegraphics[width=10cm]{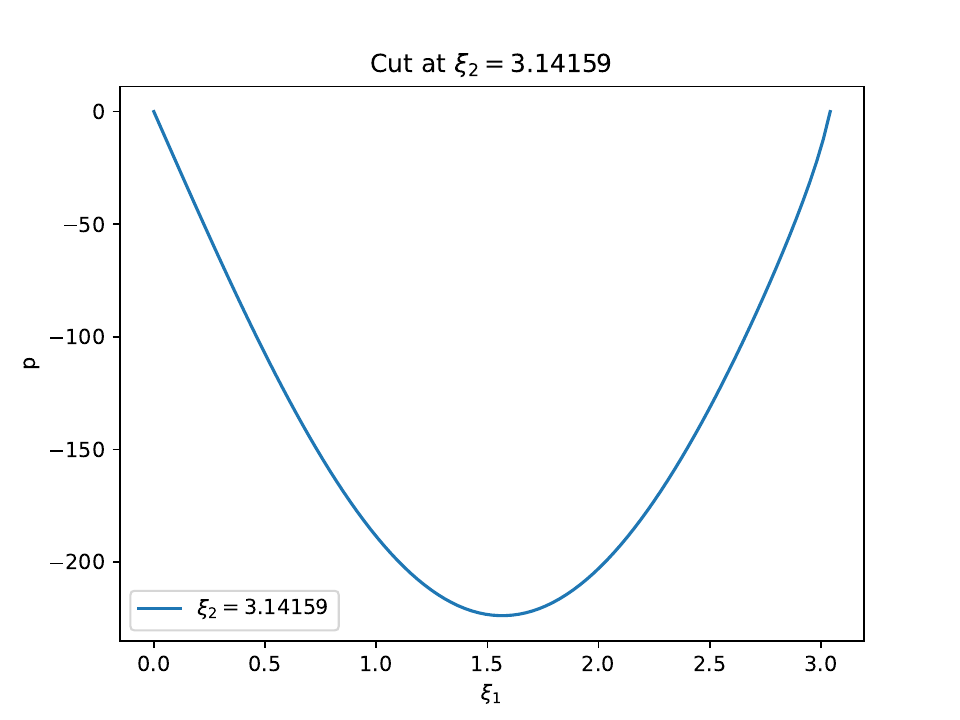}
\caption{$\xi_2$-cut in example \ref{case-7}.}
\label{fig-Corte-theta-7}
\end{center}
\end{figure}

\begin{figure}[htbp]
\begin{center}
\includegraphics[width=10cm]{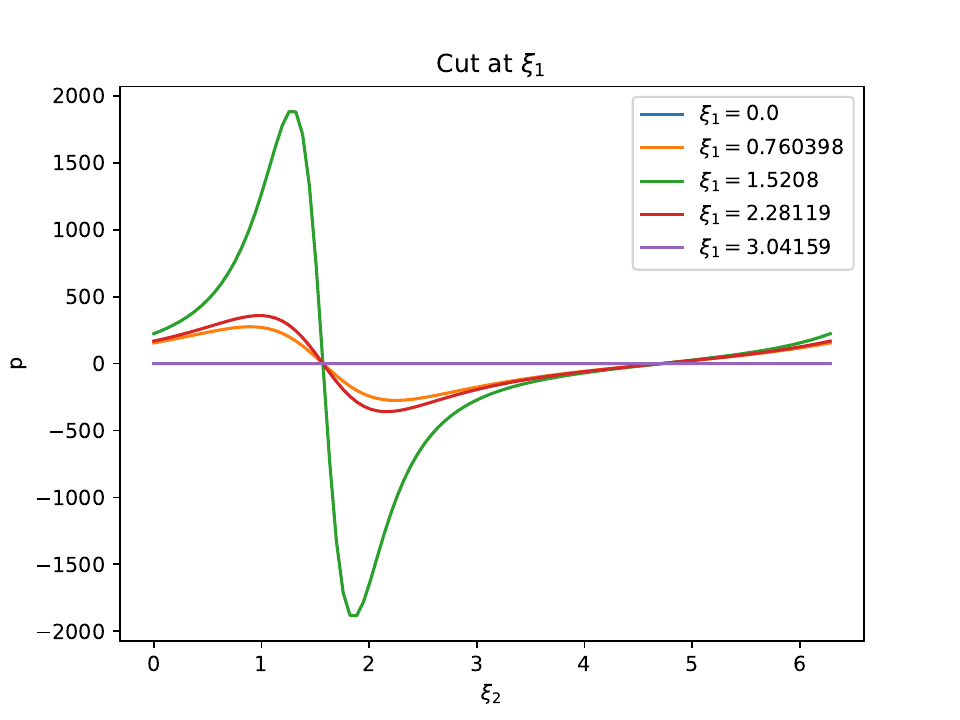}
\caption{$\xi_1$-cuts in example \ref{case-7}.}
\label{fig-Corte-phi-7}
\end{center}
\end{figure}

To perform the simulation, we used P2 finite elements in FreeFem++ on a mesh of 20,000 triangles (10,201 vertices). The computed pressure distribution is presented in Figure \ref{fig-Presion-7}, a cross-section at $\xi_2=\pi$ is displayed in Figure \ref{fig-Corte-theta-7}, and several cross-sections for constant $\xi_1$ are shown in Figure \ref{fig-Corte-phi-7}. We observe in Figure \ref{fig-Corte-phi-7} that the pressure at $\xi_1=0$ is constant and coincides with the value prescribed at $\xi_1=a$.

\stepcounter{contadorCaso}

\subsubsection{Case \arabic{contadorCaso}} \label{case-7-b}

In this second case, we solve equation \eqref{eq-var-abs} with the following parameter values:

\begin{align}
&R=1, \quad c_0 = 0.1, \quad c_1=0, \quad c_2=0, \quad c_3=0, 
\label{eq-parameter-value-1} \\
&\omega_1 = \omega_2 = 0, \quad \omega_3 = 1, \\
&\mu = 1, a=\pi-0.1, \\
&p_a= 1000 + 1000\sin(\xi_2) \  \textrm{on}\ \xi_1=a.
\end{align}

\begin{figure}[htbp]
\begin{center}
\includegraphics[width=12cm]{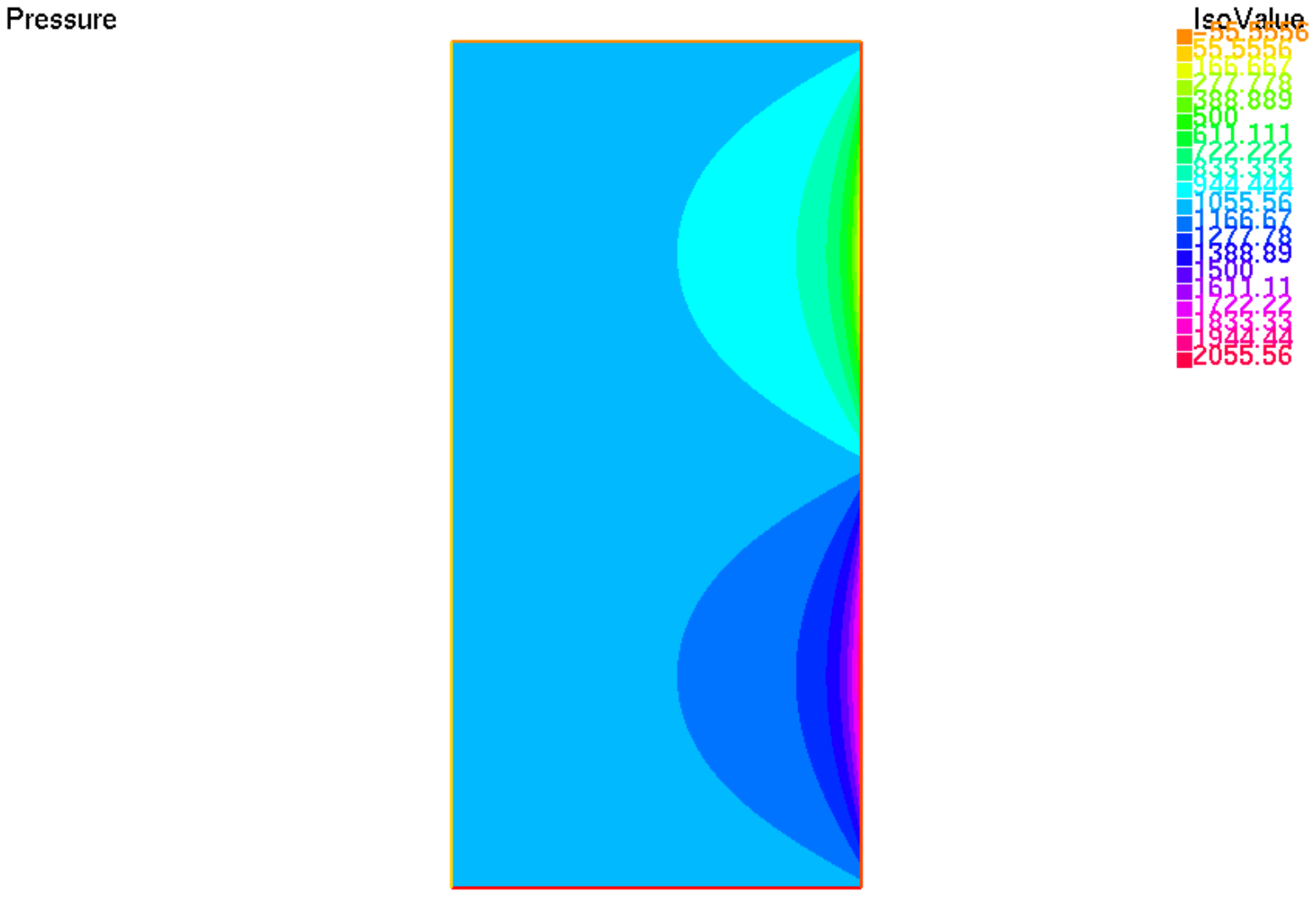}
\caption{Pressure distribution in example \ref{case-7-b}.}
\label{fig-Presion-7-b}
\end{center}
\end{figure}

\begin{figure}[htbp]
\begin{center}
\includegraphics[width=10cm]{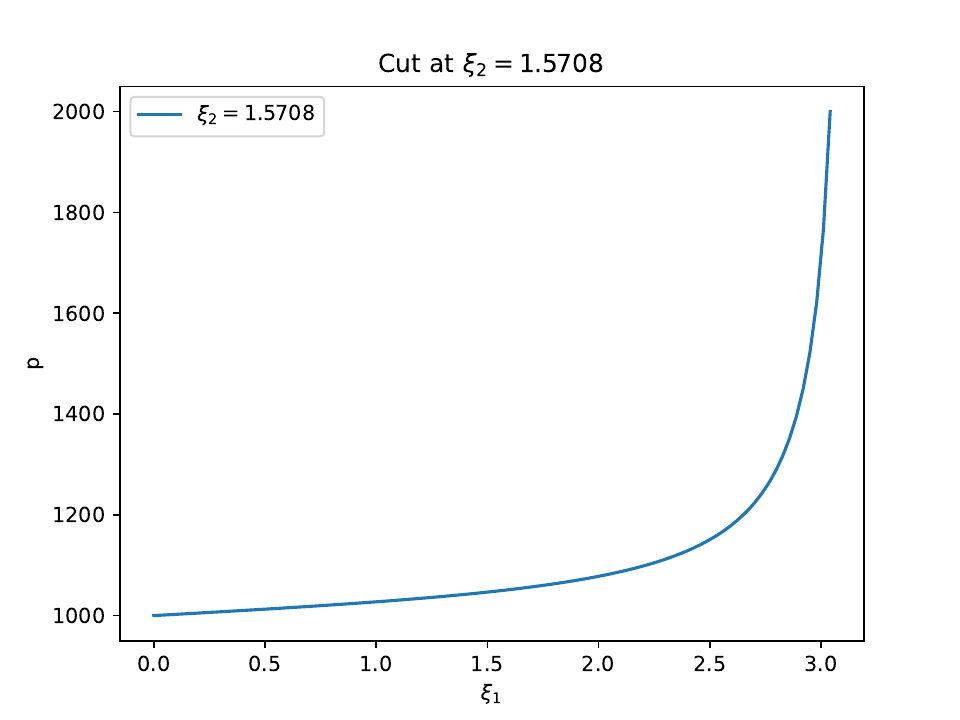}
\caption{$\xi_2$-cut in example \ref{case-7-b}.}
\label{fig-Corte-theta-7-b}
\end{center}
\end{figure}

\begin{figure}[htbp]
\begin{center}
\includegraphics[width=10cm]{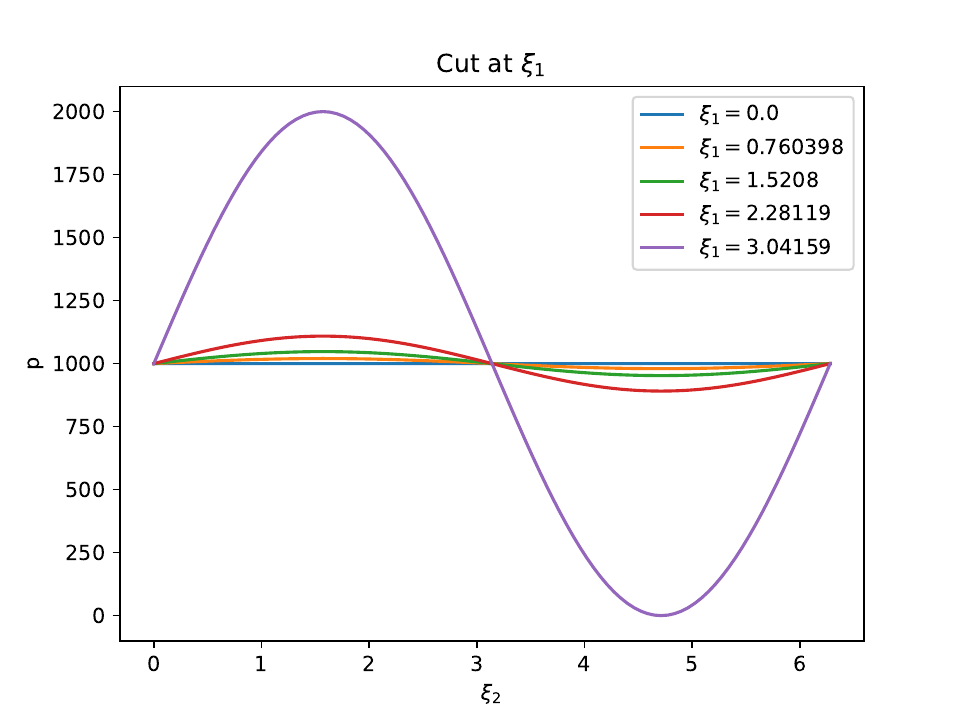}
\caption{$\xi_1$-cuts in example \ref{case-7-b}.}
\label{fig-Corte-phi-7-b}
\end{center}
\end{figure}

The computed pressure distribution is presented in Figure \ref{fig-Presion-7-b}, a cross-section at $\xi_2=\pi/2$ is displayed in Figure \ref{fig-Corte-theta-7-b}, and several cross-sections for constant $\xi_1$ are shown in Figure \ref{fig-Corte-phi-7-b}. We have used the same discretization as in the previous example.

Due to the choice of parameters $c_1$ and $c_2$ in \eqref{eq-parameter-value-1}, the coefficients of the Reynolds equation are no longer functions of $\xi_2$. Consequently, the average pressure of the solution to \eqref{Reynolds_esfer} can be computed analytically (see Appendix \ref{case-3-n}). From \eqref{eq-int-p-9} we deduce that $p=1000$ at $\xi_1=0$. This is exactly the value obtained numerically, as can be seen in Figure \ref{fig-Corte-phi-7-b}.

\stepcounter{contadorCaso}

\subsubsection{Case \arabic{contadorCaso}} \label{case-1-n}

The aim of this section and the next one is to determine whether problem \eqref{eq-var-abs} can be approximated by a sequence of non-singular problems in which we introduce a second supply hole at $\xi_1 = \varphi_0$. To this end, we solve \eqref{eq-var-abs} on $D_{\varphi_0, a}=(\varphi_0,a)\times (0,2\pi)$ instead of $D_a =(0,a)\times (0,2\pi)$, and impose the Dirichlet condition $p=0$ on $\xi_1=\varphi_0$, for $\varphi_0=0.1,\,0.01$ and $0$. The remaining parameters are chosen as in case \ref{case-7} (see \eqref{eq-p-c-1-1}-\eqref{eq-p-c-1-3}).

It should be noted that these problems are mathematically well-posed provided that $\varphi_0 > 0$, since the singularity in the variational formulation \eqref{eq-var-abs} is restricted to $\xi_1 = 0$. Moreover, even the limiting case $\varphi_0 = 0$ can be numerically solved using FreeFem++, as the integrals appearing in the finite element approximation of \eqref{eq-var-abs} can be correctly computed. To solve these problems, we use the same discretization as in the two previous cases.

\begin{figure}[htbp]
\begin{center}
\includegraphics[width=12cm]{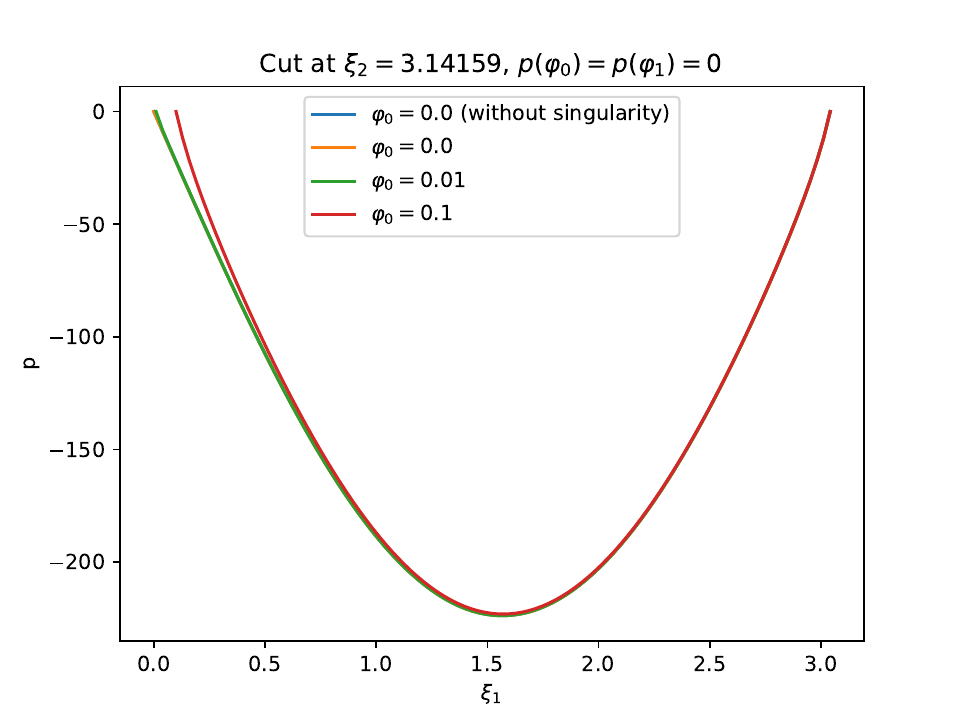}
\caption{$\xi_2$-cut in example \ref{case-1-n}.}
\label{fig-Cortes-theta-1}
\end{center}
\end{figure}

We can observe in Figure \ref{fig-Cortes-theta-1} that the solution to the problem with the Dirichlet condition prescribed at $\xi_1=\varphi_0$ converges to the solution obtained when the Dirichlet condition is imposed directly at $\xi_1=0$. 

Furthermore, this solution coincides with the solution to problem \eqref{eq-var-abs}. This occurs because the Dirichlet condition prescribed in the approximating problems, namely $p(\varphi_0)=0$, matches the computed value at $\xi_1=0$ of the singular problem \eqref{eq-var-abs}. However, this coincidence does not occur if we impose a different Dirichlet condition at $\xi_1=\varphi_0$, as we shall see in the following example.

\stepcounter{contadorCaso}

\subsubsection{Case \arabic{contadorCaso}} \label{case-2-n}

We now consider the same parameters as in case \ref{case-1-n}, but replacing the Dirichlet condition at $\xi_1=\varphi_0$ by $p=100$.

\begin{figure}[htbp]
\begin{center}
\includegraphics[width=12cm]{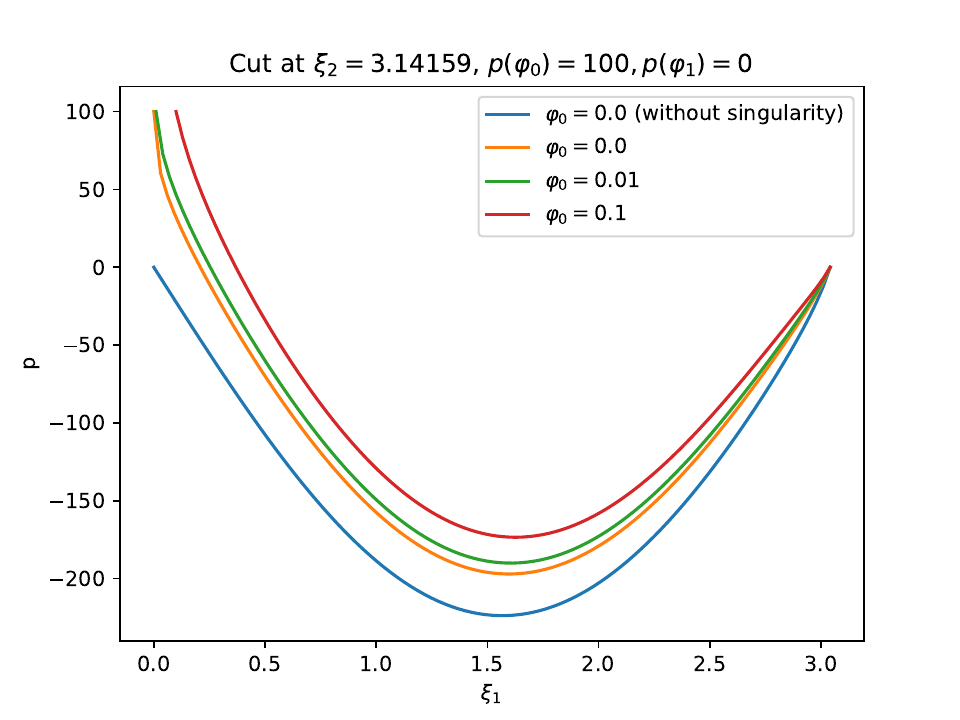}
\caption{$\xi_2$-cut in example \ref{case-2-n}. Coarse mesh.}
\label{fig-Cortes-theta-2}
\end{center}
\end{figure}

First, we use the same discretization as in the previous case. In Figure \ref{fig-Cortes-theta-2}, we observe that the solutions obtained by prescribing the Dirichlet condition at $\xi_1=\varphi_0$ converge, as $\varphi_0\to0$, to the solution computed by imposing the Dirichlet condition at $\xi_1=0$, but not to the solution of problem \eqref{eq-var-abs}.

\begin{figure}[htbp]
\begin{center}
\includegraphics[width=12cm]{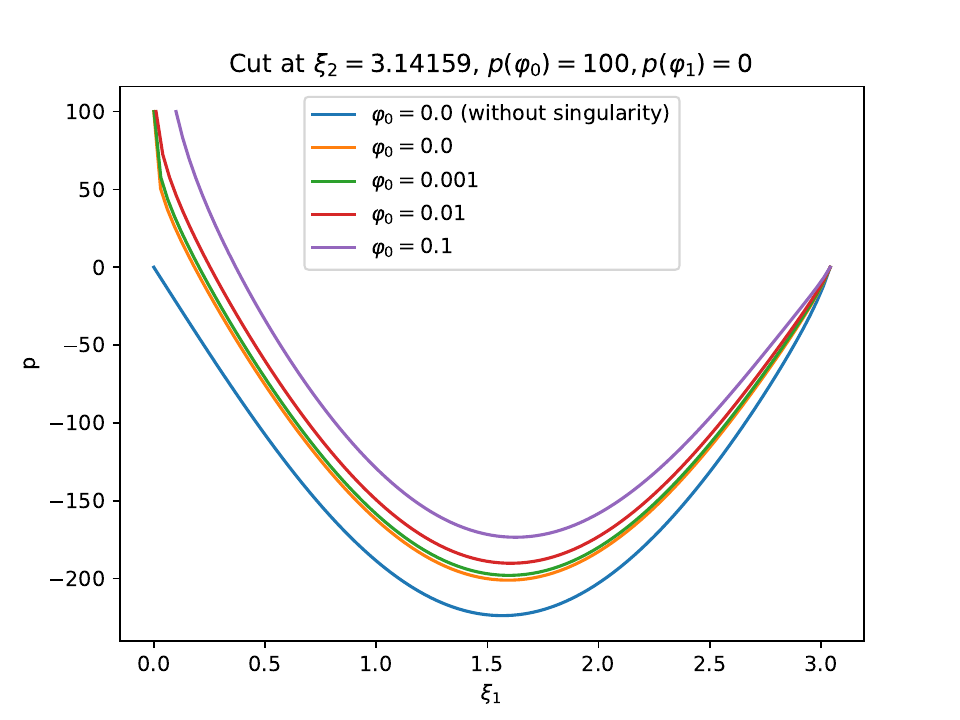}
\caption{$\xi_2$-cut in example \ref{case-2-n}. Finer mesh.}
\label{fig-Cortes-theta-2b}
\end{center}
\end{figure}

To rule out a boundary-layer phenomenon, we next consider a finer mesh (500,000 triangles, 251,001 vertices) and also include the case $\varphi_0=0.001$. Figure \ref{fig-Cortes-theta-2b} shows that the same behavior (see also Figure \ref{fig-Cortes-theta-2}) persists with this finer discretization. This confirms that the limiting solution depends on the boundary condition imposed at the supply hole, and therefore does not necessarily coincide with the solution of the singular problem.

\section{Conclusions} \label{sec-conclusions} 

In this article, we present a lubrication model derived in~\cite{RodTab2022}, which generalizes the classical Reynolds equation, extending its applicability to any two closely spaced smooth surfaces. To validate our model, we compare it with various models found in the literature, observing that the different special cases can be derived from our general formulation.

In Section \ref{sec-cylinders}, we compare our model, applied to the scenario where the lubricant is confined between two cylinders, with those presented in \cite{BayadaChambat1991} and \cite{KimJangHa2012}. In Section \ref{sec-conical-bearing}, we analyze our model in the context of a conical bearing, contrasting it with the model introduced in \cite{KimJangHa2012}. Finally, in Section \ref{sec-spheres}, we examine the case when the lubricant is located between two spheres, comparing our model with those from \cite{GoenkaBooker1980,KimJangHa2012,Jin2006,Meyer2003}. In this last section, we also demonstrate the existence and uniqueness of the solution to the lubrication problem of a spherical bearing in the case where one of the singular points of equation \eqref{Reynolds_esfer} is part of the computational domain. Furthermore, through several numerical examples, we show that the singular case cannot, in general, be recovered as the limit of non-singular problems.

Our model is amenable to further generalizations. For example, in \cite{Jin2006}, the author suggests that future theoretical research on elastohydrodynamic lubrication should take into account surface roughness. This new model could be adapted to incorporate this factor. Additionally, the author notes that most lubrication studies reported in the literature have assumed perfectly spherical contact surfaces; however, the effect of non-sphericity is crucial for hard-on-hard bearings and should be considered in future lubrication models. Our formulation naturally addresses such non-spherical geometries.

In \cite{RodTab2022, RodTab2022b} we observed that 
 the behavior of a viscous fluid moving between two closely spaced surfaces varies significantly depending on the boundary conditions of the problem. If the pressure differences are sufficiently large, the fluid is governed by equation \eqref{Reynolds_gen}; otherwise, its dynamics are described by those of a shallow water problem. In \cite{RodTab2022c}, we present a new model that generalizes and encompasses both models, as it exhibits the same asymptotic behavior attributed to the Navier--Stokes equations in \cite{RodTab2022}.

\section*{Acknowledgements}
This work has been partially supported by Project PID2024-158035NB-I00 funded by \\ 
MCIN/AEI/10.13039/501100011033/ and FEDER, EU.

\appendix 

\section{Poincar\'e type inequality} \label{appendix-A}

Next, we will prove a Poincar\'e inequality in the space $H_0$, which will allow us to establish  Theorem~\ref{theorem-1}.

\begin{lemma} \label{th-ineq-H}
There exists $C>0$ such that 
\begin{equation}
\left | q \right |_0 \leq C \left | q \right |_H 
\textrm{ for all } q \in H_0 \label{eq-P-ineq-2} 
\end{equation}
\end{lemma}
\begin{proof}
Let us initially consider $q\in \mathcal{H}_0$. Then, for any $\xi_2 \in (0, 2\pi)$, the function $u(\xi_1)=q(\xi_1,\xi_2)$ belongs to $C^\infty(\varepsilon,a)$ for any $\varepsilon>0$ and satisfies 
\begin{equation}
A = \int_0^a (u'(\xi_1))^2 \sin (\xi_1)\, d\xi_1 < \infty,
\end{equation}

Since $u(a)=0$, we have for all $x\in (0,a)$, 
\begin{align}
&u(x) = - \int_x^a u'(t)\, dt \Rightarrow \left | u(x) \right |^2 = \left ( \int_x^a u'(t) \frac{\sqrt{\sin t}}{\sqrt{\sin t}}\, dt \right )^2 \nonumber \\
&\quad \Rightarrow \left | u(x) \right |^2 \le 
\left ( \int_x^a (u'(t))^2 \sin t\, dt \right ) 
\left ( \int_x^a \frac{1}{\sin t}\, dt \right ) \le 
A \left ( \int_x^a \frac{1}{\sin t}\, dt \right ) .
\end{align}

Consequently,
\begin{align}
&\left | u(x) \right |^2 \sin x \le A \left ( \int_x^a \frac{1}{\sin t}\, dt \right ) \sin x \nonumber \\
&\quad \Rightarrow \int_\varepsilon^a \left | u(x) \right |^2 \sin x\, dx \le A \int_\varepsilon^a \int_x^a \frac{\sin x}{\sin t}\, dt dx = A \int_\varepsilon^a \int_\varepsilon^t \frac{\sin x}{\sin t}\, dx dt \nonumber \\
&\quad = A \int_\varepsilon^a \frac{\cos \varepsilon - \cos t}{\sin t}\, dt = A \int_\varepsilon^a \frac{\cos \varepsilon - (\cos^2 (t/2) - \sin^2(t/2))}{\sin t}\, dt \nonumber \\
&\quad = A \int_\varepsilon^a \frac{\cos \varepsilon - 1 +  2\sin^2(t/2)}{\sin t}\, dt 
= A \int_\varepsilon^a \frac{\cos \varepsilon - 1}{\sin t}\, dt
+ A \int_\varepsilon^a \frac{2\sin^2(t/2)}{\sin t}\, dt \nonumber \\
&\quad = A \int_\varepsilon^a \frac{\cos \varepsilon - 1}{\sin t}\, dt
+ A \int_\varepsilon^a \frac{2\sin^2(t/2)}{2 \sin (t/2) \cos(t/2)}\, dt \nonumber \\
&\quad = 
A \int_\varepsilon^a \frac{\cos \varepsilon - 1}{\sin t}\, dt
+ A \int_\varepsilon^a \tan(t/2)\, dt. \label{eq-est-1}
\end{align} 

A direct computation yields
\begin{align}
\int_\varepsilon^a \frac{1}{\sin t}\, dt &= 
\ln \sqrt{\left | \frac{\cos a - 1}{\cos a + 1} \right |} 
- \ln \sqrt{\left | \frac{\cos \varepsilon - 1}{\cos \varepsilon + 1} \right |} \label{eq-est-2} \\
\int_\varepsilon^a \tan(t/2)\, dt &= 2\ln \left | \cos (\varepsilon/2) \right | - 2\ln \left | \cos (a/2) \right | .
\label{eq-est-3}
\end{align}

We deduce from \eqref{eq-est-1}-\eqref{eq-est-3} that 

\begin{equation}
    \int_0^a u(x) ^2 \sin x\, dx=\lim_{\varepsilon\to 0} \int_{\varepsilon}^a u(x) ^2 \sin x\, dx\leq 
    \left ( - 2 \ln (\cos (a/2) ) \right ) \int_0^a (u'(x))^2 \sin x\, dx. \label{eq-ineq-1-d}
\end{equation}

Integrating \eqref{eq-ineq-1-d} with respect to $\xi_2$, we obtain \eqref{eq-P-ineq-2} for every $q\in \mathcal{H}_0$. The result for all $q\in H_0$ (that is, \eqref{eq-P-ineq-2}) then follows from the density of $\mathcal{H}_0$ in $H_0$.

\end{proof}

\section{Averaged solution for $c_1=c_2=0$} \label{case-3-n}

To better understand the behavior observed in cases \ref{case-7} and \ref{case-7-b}, let us consider the equations \eqref{Reynolds_esfer} by setting $c_1(t) = c_2(t) = 0$ in \eqref{hee}, so that $h$ does not depend on $\xi_2$.

Let us now introduce the notation 
\begin{equation}
\bar{u}(\xi_1, t) = \frac{1}{2\pi} \int_0^{2\pi} u(\xi_1, \xi_2, t)\, d\xi_2 \label{eq-average}
\end{equation}
and integrate \eqref{Reynolds_esfer} with respect to $\xi_2$. Taking \eqref{eq-Reynolds-spheric-ccp2} into account, we find
\begin{equation}
\frac{\partial}{\partial \xi_1} \left ( h^3 \sin \xi_1 
\frac{\partial \bar{p}}{\partial \xi_1} \right ) = -12\mu R^2 c_3'(t) \sin \xi_1 \cos \xi_1. \label{eq-int-p-1}
\end{equation}

If we now integrate \eqref{eq-int-p-1} with respect to $\xi_1$, we deduce that 
\begin{equation}
h^3 \sin \xi_1 \frac{\partial \bar{p}}{\partial \xi_1} = k_1 - 6\mu R^2 c_3'(t) \sin^2 \xi_1. \label{eq-int-p-2}
\end{equation}

Consequently, $\frac{\partial \bar{p}}{\partial \xi_1}$ is bounded at $\xi_1=0$ if and only if $k_1=0$, and hence
\begin{equation}
h^3 \sin \xi_1 \frac{\partial \bar{p}}{\partial \xi_1} = - 6\mu R^2 c_3'(t) \sin^2 \xi_1 \Rightarrow 
\frac{\partial \bar{p}}{\partial \xi_1} = \frac{- 6\mu R^2 c_3'(t) \sin \xi_1}{h^3}. \label{eq-int-p-3}
\end{equation}

Integrating again with respect to $\xi_1$, we arrive at
\begin{equation}
\bar{p}(\xi_1, t) - \bar{p}(0, t) = -6\mu R^2 c_3'(t) \int_0^{\xi_1} \frac{\sin \tau}{h^3}\, d\tau. \label{eq-int-p-4}
\end{equation}

Evaluating \eqref{eq-int-p-4} at $\xi_1=a$ yields
\begin{equation}
\bar{p}_a - \bar{p}(0, t) = -6\mu R^2 c_3'(t) \int_0^{a} \frac{\sin \tau}{h^3}\, d\tau \label{eq-int-p-5}
\end{equation}
and combining \eqref{eq-int-p-4} and \eqref{eq-int-p-5} gives
\begin{equation}
\bar{p}(\xi_1, t) = \bar{p}_a + 6\mu R^2 c_3'(t) \int_{\xi_1}^a \frac{\sin \tau}{h^3}\, d\tau. \label{eq-int-p-6}
\end{equation}

Using \eqref{eq-p-*}, we obtain
\begin{equation}
p(0, \xi_2, t) = \bar{p}(0, t) = 
\bar{p}_a + 6\mu R^2 c_3'(t) \int_{0}^a \frac{\sin \tau}{h^3}\, d\tau. \label{eq-int-p-7}
\end{equation}

Finally, if we assume that $c_3'(t)=0$, then 
\begin{align}
\bar{p}(\xi_1, t) & = \bar{p}_a \label{eq-int-p-8} \\
p(0, \xi_2, t) & = \bar{p}_a. \label{eq-int-p-9}
\end{align}

\end{document}